\documentclass[11pt,reqno]{amsart}
\usepackage[T1]{fontenc}
\usepackage{lmodern}
\usepackage{amsmath,amssymb,mathtools,booktabs}
\usepackage{microtype}
\usepackage{needspace}
\usepackage[a4paper,margin=29mm,headheight=14pt]{geometry}
\usepackage{xcolor}
\usepackage[numbers,sort&compress]{natbib}
\usepackage{xparse}
\usepackage[pagebackref=true,colorlinks=true,linkcolor=blue,
  citecolor=blue,urlcolor=black]{hyperref}

\renewcommand*{\backrefalt}[4]{%
  \ifcase#1\relax
  \or (cited on page~#2)%
  \else (cited on pages~#2)%
  \fi}

\makeatletter
\renewcommand{\l@subsection}{\@tocline{2}{0pt}{3pc}{3pc}{}}
\makeatother

\newtheorem{theorem}{Theorem}[section]
\newtheorem{lemma}[theorem]{Lemma}
\newtheorem{proposition}[theorem]{Proposition}
\newtheorem{corollary}[theorem]{Corollary}
\newtheorem{conjecture}{Conjecture}
\newtheorem{question}{Question}
\theoremstyle{definition}
\newtheorem{example}[theorem]{Example}
\newtheorem{remark}[theorem]{Remark}
\numberwithin{equation}{section}
\newcommand{\g}{\mathfrak g}
\newcommand{\va}{\mathfrak a}
\newcommand{\C}{\mathbb C}
\newcommand{\R}{\mathbb R}
\newcommand{\mc}{\mathcal C}
\newcommand{\ol}{\overline}
\newcommand{\Ric}{\operatorname{Ric}}
\DeclareMathOperator{\tr}{tr}
\DeclareMathOperator{\ad}{ad}

\newcommand{\re}{\operatorname{Re}}
\newcommand{\ka}{K\"ahler}
\newcommand{\mix}{\mc^{(k)}_{\alpha,\beta}}
\newcommand{\second}{\mc^{(2)}_{\alpha,\beta}}
\newcommand{\proofref}[1]{\begin{proof}[Proof of Theorem~\ref{#1}]}
\allowdisplaybreaks
\title[Constant $k$th-mixed curvature and Chern Flatness on Hermitian Manifolds]{Constant $k$th-mixed curvature and Chern Flatness on Hermitian Manifolds}
\author{Dongmei Zhang}
\address{Dongmei Zhang. School of Mathematical Sciences, Chongqing Normal University, Chongqing 401331, China}
\email{2250825921@qq.com}
\author{Fangyang Zheng}
\address{Fangyang Zheng. School of Mathematical Sciences, Chongqing Normal University, Chongqing 401331, China}
\email{20190045@cqnu.edu.cn; franciszheng@yahoo.com}
\thanks{Zheng is the corresponding author and is partially supported by National Natural Science Foundation of China with the grant No. 12471039 and 12626201.}

\date{}
\begin{document}
\begin{abstract}
In a recent work, Chen and Tang introduced four mixed curvatures by combining the holomorphic sectional curvature with the four Chern Ricci curvatures. 
In this paper, we study Hermitian Lie algebras with constant $k$th-mixed curvature. 
For Hermitian Lie algebras admitting a $J$-invariant abelian ideal of real codimension two, 
we classify the solutions of the constant $k$th-mixed curvature equation with nonzero coefficient of the holomorphic sectional curvature. The constant always vanishes.
 We give a normal form for the non-Chern-flat solutions, which occur on non-unimodular almost abelian Lie algebras at two exceptional coefficient ratios. 
Constancy forces Chern flatness for $k=2$ and, under unimodularity, for all four choices of $k$.

We also obtain rigidity results for nilpotent Lie algebras and two-step solvable Lie algebras with $J$-invariant derived algebra.
Finally, we study the third and fourth mixed curvatures on Hermitian manifolds with parallel Bismut torsion. We find an exceptional compact balanced threefold whose mixed curvature vanishes but which is not Chern-flat.
\end{abstract}
\maketitle

\tableofcontents

\section{Introduction}
Complete Kähler manifolds with constant holomorphic sectional curvature are called complex space forms. Their universal covering spaces are either the complex projective space $\mathbb{C}\mathbb{P}^n$, the complex Euclidean space $\mathbb{C}^n$, or the complex hyperbolic space $\mathbb{C}\mathbb{H}^n$, equipped with (scalings of) their standard metrics. Complete simply connected Kähler manifolds with constant holomorphic sectional curvature were classified by Hawley~\cite{Hawley} and Igusa~\cite{Igusa}.
On a Hermitian manifold, the Chern curvature tensor need not have the K\"ahler symmetries~\citep{Kobayashi,YZ}.
Let $(M^n,g)$ be a Hermitian manifold and let $R$ denote the curvature tensor of its Chern connection. Recall that the holomorphic sectional curvature of $g$ in the direction of a nonzero vector $X\in T^{1,0}_pM$ is defined by
\begin{equation}\label{eq1.1}
 H(X)=\frac{R(X,\overline X,X,\overline X)}{|X|^4}.
\end{equation}
For a general Hermitian metric, polarization of $R$ only captures the part symmetric in the two unbarred indices and the two barred indices. So the condition $H\equiv c$ at each point is not enough to determine the full curvature tensor. We wonder whether compactness can supply those missing symmetries. This leads to the following well-known conjecture (see, for instance, \cite{CZ}).

\begin{conjecture}[Constant holomorphic sectional curvature conjecture]\label{1}
  Let $(M^n,g)$ be a compact Hermitian manifold with $H\equiv c$. If $c\ne0$, then $g$ is K\"ahler. If $c=0$, then $g$ is Chern-flat, that is, $R\equiv0$.
\end{conjecture}

The second assertion of Conjecture~\ref{1} was recently disproved by Qin and Tian \citep[Theorem~E]{QT},
who constructed compact balanced Hermitian manifolds with vanishing holomorphic sectional curvature and nonvanishing Chern curvature in every complex dimension $n\geq7$.
It is therefore natural to ask under what additional geometric assumptions Chern flatness can still be obtained.

It is worth pointing out that the two conclusions are quite different.
For instance, a compact quotient of a nonabelian complex Lie group, equipped with a Hermitian metric induced by a left-invariant one, is Chern-flat and non-K\"ahler. 
In fact, a left-invariant unitary frame on the group is holomorphic, while its Lie brackets need not vanish.
For the structure of compact Chern-flat manifolds, see Boothby~\cite{Boothby}.

A related question arises if, instead of prescribing $H$, one prescribes a linear combination of $H$ and the Ricci curvature. 
In their study of K\"ahler manifolds, Chu--Lee--Tam~\cite{CLT} considered the mixed curvature
 
\begin{equation}\label{def}
 \mix(X)=\alpha\frac{\Ric^{(k)}(X,\bar X)}{|X|^2}+\beta H(X),\qquad 0\ne X\in T^{1,0}M,
\end{equation}
where $\alpha,\beta$ are real constants. $k=1,2,3,4$ specifies the contraction of $R$ in \eqref{ric}.
Throughout the paper $n\ge2$, $\alpha,\beta\in\R$ and $\beta\ne0$. We require $\mix(X)=c$ for every nonzero $X$, with the same real number $c$. 
For the last two contractions this is an equality of complex numbers.

On a K\"ahler manifold, all the Chern Ricci curvatures coincide. Thus, $\mathcal C^{(k)}_{1,-1}$ and
$\mathcal C^{(k)}_{1,1}$ reduce to the orthogonal Ricci curvature $\operatorname{Ric}^{\perp}$ introduced by Ni--Zheng \cite{NZ} and the curvature $\operatorname{Ric}^{+}$ introduced by Ni \cite{Ni}, respectively.
Weighted versions and their applications to positivity were studied in \citep{BT2023,CLT}. The curvature inequalities in this subject are closely related to the positivity of the canonical bundle and to rational connectedness \citep{TY,WY,Yang}. 

On a general Hermitian manifold, however, the first and second Chern Ricci curvatures need not coincide.
Indeed, completing $X=e_1$ to a unitary frame
$\{e_1,\ldots,e_n\}$, we have
$$
\mathcal C^{(1)}_{1,-1}(X)
=\sum_{j=2}^{n}R(X,\overline X,e_j,\overline{e_j}),
$$
whereas
$$
\mathcal C^{(2)}_{1,-1}(X)
=\sum_{j=2}^{n}R(e_j,\overline{e_j},X,\overline X).
$$
These two quantities agree in the K\"ahler case but may differ in the general Hermitian setting.
Similarly, the third and fourth Chern Ricci curvatures give rise to two further notions of mixed curvature.

It is therefore natural to investigate the extent to which the choice of the Chern Ricci curvature affects the geometry of Hermitian manifolds with constant mixed curvature.
In this paper, we consider all four types of mixed curvature
$\mathcal{C}^{(k)}_{\alpha,\beta}$, $k=1,2,3,4$,
with particular emphasis on the rigidity consequences of the constant mixed curvature condition.

In this notation, W.~Chen and Tang~\citep{WCT} proposed the following conjecture.

\begin{conjecture}[W.~Chen--Tang {\citep{WCT}}] \label{conj:k-mixed}
Let $(M^n,g)$ be a compact Hermitian manifold of complex dimension $n\ge2$. 
Suppose that for some $k\in\{1,2,3,4\}$ and some real constants $\alpha,\beta$ with $\beta\ne0$, the $k$th-mixed curvature $\mathcal{C}^{(k)}_{\alpha,\beta}$ is a nonzero constant. Then $g$ is K\"ahler.
\end{conjecture}

Several remarks are in order. First, even on a complex space form the constant $c$ may vanish when $H$ does not. Indeed, if $H\equiv h$ on a complex space form, then $\Ric^{(k)}=\tfrac12(n+1)h\,g$ for every $k$. Hence
$$
  \mathcal{C}^{(k)}_{\alpha,\beta}
 =\tfrac12\bigl((n+1)\alpha+2\beta\bigr)h.
$$
This explains the special role of the relation $(n+1)\alpha+2\beta=0$.
In this case, W.~Chen and K.~Tang~\citep[Theorem~1.3]{WCT} proved that a compact Hermitian manifold with vanishing $k$th-mixed curvature is balanced, that is, $d\omega^{n-1}=0$ for the fundamental form $\omega$.

Secondly, the restriction $\beta\ne0$ has a different significance for the first and second Ricci curvatures. If $\Ric^{(1)}=\lambda g$ for a nonzero constant $\lambda$, then $\lambda\omega$ is the first Chern Ricci form, which is closed. 
Hence $g$ is K\"ahler. The same argument does not apply to $\Ric^{(2)}$, as can be seen from the following example.

Consider the standard Hopf manifold
$$
 M=(\mathbb C^n\setminus\{0\})/\langle z\mapsto qz\rangle,
 \qquad 0<|q|<1,\qquad g_{i\bar j}=\frac{\delta_{ij}}{|z|^2},
 \quad n\ge2.
$$
On the covering space, a direct computation gives
$$
 R_{i\bar j p\bar s}
 =\left(\frac{\delta_{ij}}{|z|^2}
       -\frac{\bar z_i z_j}{|z|^4}\right)g_{p\bar s}.
$$
Taking the two traces in turn, we obtain, for any unit vector $X$,
$$
 \Ric^{(1)}(X,\overline X)=nH(X),\qquad
 \Ric^{(2)}(X,\overline X)=n-1.
$$
Consequently,
$$
\mathcal{C}^{(1)}_{\alpha,\beta}(X)=(n\alpha+\beta)H(X),\qquad
\mathcal{C}^{(2)}_{\alpha,\beta}(X)=(n-1)\alpha+\beta H(X).
$$
Now $H$ is zero in the radial direction and is equal to one in every direction orthogonal to it. Thus the first mixed curvature vanishes identically when $n\alpha+\beta=0$, 
whereas the second mixed curvature is never constant for $\beta\ne0$. If we were to allow $\beta=0$,
this same non-K\"ahler metric would give a counterexample to Conjecture~\ref{conj:k-mixed} for $k=2$ and $\alpha\ne0$.

The distinction between the first and second contractions in the Hopf example already appears in the rigidity theory of compact Hermitian surfaces. 
For $k=1$, Tang~\citep{Tang} proved that constancy of the mixed curvature forces the metric to be K\"ahler unless both $c=0$ and $2\alpha+\beta=0$. 
In complex dimension two the Hopf example realizes precisely this exceptional case. 
For $k=2$, W.~Chen and Tang~\citep{WCT} proved that the metric is K\"ahler even when $c=0$, with no further restriction on the coefficients.

For $c\ne0$, the surface case admits a common argument for all four contractions. 
W.~Chen and Tang~\citep{WCT} showed that a compact Hermitian surface with constant $k$th-mixed curvature is self-dual.
On compact Hermitian surfaces the work of Balas, Balas--Gauduchon and Apostolov--Davidov--Mu\v{s}karov gave the classical rigidity results \citep{Balas,BG,ADM}. In higher dimensions the loss of curvature symmetries is essential \citep{YZ}. Pluriclosed metrics, real bisectional curvature and vanishing curvature conditions give related problems \citep{RZ,XYZ,BT2025}. 
Tang andWang~\citep{TW} proved that on a compact locally conformally K\"ahler manifold of any complex dimension $n\ge2$, a nonzero constant $k$th-mixed curvature forces the metric to be K\"ahler.
Together these results establish Conjecture~2 for every $k$ in complex dimension two.

In higher dimensions the answer depends on $k$ even when $c\ne0$.
S.~Chen and Tang~\citep[Theorems~1.1 and~1.2]{SCT} proved Conjecture~\ref{conj:k-mixed} for $k=1,3,4$ in all complex dimensions $n\ge3$.
For $k=2$, they constructed, in every odd complex dimension $2m+1\ge3$, a compact complex manifold carrying a Hermitian metric with
$$
  \mathcal C^{(2)}_{1,m}\equiv 2m.
$$
The underlying complex manifold admits no K\"ahler metric.
Thus the second contraction, which forces K\"ahlerness on surfaces at $c=0$, also provides counterexamples to the nonzero-constant conjecture in higher dimensions.

For left-invariant metrics, the Lie bracket provides additional constraints on the Chern curvature.
Earlier results in this direction concerned the case $\alpha=0$.
Li and Zheng~\citep{LZ2022,LZ2025} proved that constant Chern holomorphic sectional curvature forces Chern flatness on complex nilmanifolds and on compact Lie--Hermitian manifolds whose Lie algebras are almost abelian or contain a $J$-invariant abelian ideal of real codimension two. 
Huang and Zheng~\citep{HZ} obtained the same conclusion for solvmanifolds with $J$-invariant commutator.

Chen and Zheng~\citep[Theorems~1 and~2]{CZ} extended these results to the first mixed curvature. In each of the above classes, constancy of $\mathcal C^{(1)}_{\alpha,\beta}$ forces $c=0$ and $R=0$. 
Their results also cover the case in which $\mathfrak g'+J\mathfrak g'$ is nilpotent, where $\mathfrak g'=[\mathfrak g,\mathfrak g]$.
For a unimodular two-step solvable Hermitian Lie algebra with $\mathfrak g'\ne0$ and $\alpha\beta\ne0$, 
Guo and Zhang~\citep[Theorem~5.1]{GZ2026b} showed that constancy of the first mixed curvature itself implies $J\mathfrak g'=\mathfrak g'$.
They also proved that $c=0$ and the metric is Chern-flat.

We work directly on a real Lie algebra $\mathfrak g$ endowed with an integrable complex structure $J$ and a compatible inner product $g$. 
These data define a left-invariant Hermitian structure on the simply connected Lie group $G$ with Lie algebra $\mathfrak g$.
The existence of a compact quotient $\Gamma\backslash G$ implies that $\mathfrak g$ is unimodular, 
that is, $\operatorname{tr}(\operatorname{ad}_U)=0$ for every $U\in\mathfrak g$. 
We impose no lattice assumption. For $k=1$ our unimodular results recover the corresponding special cases of the theorems above. 
For $k=2,3,4$ we ask when constancy forces Chern flatness.

Our main result concerns Hermitian Lie algebras with a $J$-invariant abelian ideal $\va$ of real codimension two. 
Put $V=\va^{1,0}$ and choose a unitary frame with $e_1=e$ orthogonal to $V$.
In a frame adapted as in Section~\ref{sub:adapted}, we write
$$
 [\bar e,e]=\lambda(e-\bar e)+v-\bar v,\qquad
 [e,y]=Py,\qquad [\bar e,y]=Ay-\bar C y\quad(y\in V),
$$
where $\lambda\ge0$, $v\in V$ and $P,A,C$ are complex
$(n-1)\times(n-1)$ matrices.

\begin{theorem}\label{cod}
  Let $(\g,J,g)$ be a Hermitian Lie algebra with a $J$-invariant abelian ideal $\va$ of real codimension two.
  Fix $k\in\{1,2,3,4\}$ and $\alpha,\beta\in\R$ with $\beta\ne0$.
  Then $\mix$ is constant if and only if one of the following holds.
  \begin{enumerate}
  \item[(i)] $g$ is Chern-flat.
  \item[(ii)] In some unitary frame adapted to $\va$,
  the structure constants satisfy
  $$
    \lambda>0,\qquad v=0,\qquad C=0,\qquad
    P=A=\lambda I_{n-1}+D,\qquad D^*=-D,
  $$
  and either $k=1$ with $n\alpha+\beta=0$ or
  $k\in\{3,4\}$ with $\alpha+\beta=0$.
  \end{enumerate}
  In both cases the constant $c$ is zero. In case~(ii), $\g$ is non-unimodular and almost abelian, and the only nonzero curvature matrix is $R_{1\bar1}=-2\lambda^2 I_n$.
  In particular, if $\g$ is unimodular or $k=2$, constancy of $\mix$ forces Chern flatness.
  \end{theorem}

In case~(ii), the skew-Hermitian part $D$ of $A$ enters the Lie bracket but drops out of the curvature. 
For fixed $\lambda>0$, every choice of $D$ gives the same holomorphic sectional curvature $H(x)=-2\lambda^2|x_1|^2$ on unit vectors. 
Example~\ref{exception} realizes both exceptional ratios with $D=0$.

\Needspace{10\baselineskip}
Recall that a Lie algebra is \emph{almost abelian} if it has an abelian ideal $\mathfrak b$ of real codimension one. 
In this case, $\mathfrak b\cap J\mathfrak b$ is a $J$-invariant abelian ideal of real codimension two, as we show in Section~\ref{AaL}.
Thus Theorem~\ref{cod} gives the following two corollaries.

\begin{corollary}\label{aa}
Let $(\g,J,g)$ be an almost abelian Hermitian Lie algebra. If $\second\equiv c$ for some $\alpha,\beta\in\R$ with $\beta\ne0$, then $c=0$ and $g$ is Chern-flat.
\end{corollary}

\begin{corollary}\label{all}
Let $(\g,J,g)$ be a unimodular almost abelian Hermitian Lie algebra. If $\mix\equiv c$ for some $k\in\{1,2,3,4\}$ and some $\alpha,\beta\in\R$ with $\beta\ne0$, then $c=0$ and $g$ is Chern-flat.
\end{corollary}

In a unitary frame determined by $\mathfrak b$ as in \eqref{br}, we have $C=0$ and $P=A$. By Corollary~\ref{cor:aa-flat}, the flatness conclusion in both corollaries is equivalent to
\begin{equation}\label{introflat}
  \lambda=0,\qquad v=0,\qquad [A,A^*]=0.
\end{equation}

We next consider nilpotent Lie algebras. Here the passage from the first contraction to the second requires a separate argument.
On a nilpotent Hermitian Lie algebra the first Chern Ricci tensor vanishes identically~\citep{LRV}. 
Hence
$$
  \mathcal C^{(1)}_{\alpha,\beta}=\beta H.
$$
The second Chern Ricci tensor need not vanish. Consequently, constancy of $\mathcal C^{(2)}_{\alpha,\beta}$ allows the directional variation of the Ricci term to cancel that of $H$. 
For the third and fourth contractions one must also account for the requirement that the mixed curvature be real in every direction.

For the second mixed curvature we distinguish between constancy and vanishing.

  \begin{theorem}\label{nil}
  Let $(\g,J,g)$ be a nilpotent Hermitian Lie algebra. If $\second\equiv c$ for some $\alpha,\beta\in\R$ with $\beta\ne0$ and
  \begin{equation}\label{range}
    \frac{\alpha}{\beta}\le -1
    \qquad\text{or}\qquad
    \frac{\alpha}{\beta}>-\frac{1}{n+2},
  \end{equation}
  then $c=0$, $g$ is Chern-flat, and $[\g^{1,0},\g^{0,1}]=0$.
  If $\second\equiv0$, then $g$ is Chern-flat and $[\g^{1,0},\g^{0,1}]=0$ whenever $(n+2)\alpha+\beta\ne0$.
  \end{theorem}
  
  The identity $[\g^{1,0},\g^{0,1}]=0$ means that the Lie bracket is complex bilinear with respect to $J$. 
  Thus $(\g,J)$ is a complex Lie algebra, which need not be abelian. 
  When $\alpha=0$, the first part of Theorem~\ref{nil} recovers, on compact quotients, the result of Li and Zheng~\citep{LZ2022} on constant holomorphic sectional curvature.
  
  The distinction between the two parts of Theorem~\ref{nil} arises in the proof. 
  We trace the polarized curvature identity and evaluate the resulting equation on the last vector of a Salamon frame.
  Together with sign estimates, this equation yields $c=0$ in the range \eqref{range}. 
  Once $c=0$ is known, the argument for Chern flatness applies to every ratio except $\alpha/\beta=-1/(n+2)$. 
  If $J$ is nilpotent in the sense of~\citep{CFGU}, Corollaries~\ref{nj} and~\ref{othernil} give $c=0$ and $R=0$ for all four contractions and every ratio $\alpha/\beta$.
  
  The same ratio $-1/(n+2)$ arises for two-step solvable Lie algebras with $J$-invariant derived algebra. 
  In this setting we can prove that $c=0$ for all four mixed curvatures without any restriction on $\alpha/\beta$.
  
  \begin{theorem}\label{two}
    Let $(\mathfrak g,J,g)$ be a two-step solvable Hermitian Lie algebra whose derived algebra $\mathfrak g'=[\mathfrak g,\mathfrak g]$ is $J$-invariant.
    If $\mathcal C^{(k)}_{\alpha,\beta}\equiv c$ for some $k\in\{1,2,3,4\}$ and some $\alpha,\beta\in\mathbb R$ with $\beta\neq0$, then $c=0$.
    Moreover, $g$ is Chern-flat if $k\in\{1,3,4\}$.
    For $k=2$, $g$ is Chern-flat if $(n+2)\alpha+\beta\neq0$ or $\dim_{\mathbb R}\mathfrak g'>n$.
    \end{theorem}

  In Theorem~\ref{two}, the derived algebra $\g'$ is a $J$-invariant abelian ideal and the quotient $\g/\g'$ is abelian with no prescribed dimension. 
  In Theorem~\ref{cod}, the quotient by $\va$ has real dimension two and need not be abelian.

  The third and fourth contractions also have a useful interpretation beyond the invariant setting. 
  On a balanced Hermitian manifold they both agree with the first contraction. 
  This leads us to consider the threefolds studied by Chen and Zheng~\citep[Theorem~3]{CZ}.
  Recall that a Hermitian metric is \emph{Bismut torsion-parallel}(BTP) if the torsion $T^b$ of its Bismut connection $\nabla^b$ satisfies $\nabla^b T^b=0$.

  To state the result, let $T$ be the Chern torsion and define the Hermitian tensor $B$ in a unitary frame by
  $$
    B(X,\bar X)=\sum_{p,q=1}^n
       \big|g(T(e_p,e_q),\bar X)\big|^2 .
  $$
  A balanced BTP threefold is of \emph{middle type} if $B$ has rank two~\citep{ZZ2025}. 
  The rank is the dimension of the image of $T\colon\Lambda^2 T^{1,0}M\to T^{1,0}M$. 
  For the next two theorems and their proofs we extend \eqref{def} to include $\beta=0$.

  \begin{theorem}\label{btpbalanced}
  Let $(M^3,g)$ be a compact balanced non-\ka\ BTP threefold.
  Suppose that $\mix\equiv c$ for some $k\in\{3,4\}$ and $(\alpha,\beta)\in\R^2\setminus\{(0,0)\}$. 
  Then $c=0$ and one of the following holds.
  \begin{enumerate}
    \item The metric $g$ is Chern-flat.
    \item $\beta=0$ and $g$ is of middle type with $\Ric^{(1)}=0$.
    \item $\beta\ne0$, $2\alpha+\beta=0$ and $g$ is of middle type
          with $\Ric^{(1)}=B$.
  \end{enumerate}
  In particular, if $\beta\ne0$ and $2\alpha+\beta\ne0$, then $g$ is Chern-flat.
  \end{theorem}

  The last alternative also occurs for the first contraction.
  It accounts for an exception to the flatness assertion in \citep[Theorem~3]{CZ}. 
  We explain the curvature calculation in Remark~\ref{czcomponent} and realize this case in Example~\ref{elliptic} on the elliptic bundle of Chen and Tang~\citep[Section~6]{SCT}.

  When $g$ is not balanced, the three Ricci tensors need no longer agree. 
  The torsion now singles out a complex line on which both terms in \eqref{def} vanish for $k=3,4$. 
  This gives a local counterpart of the vanishing result for the first contraction in \citep[Theorem~4]{CZ}.

  \begin{theorem}\label{btpnonbalanced}
  Let $(M^n,g)$ be a non-balanced BTP manifold. If $\mix\equiv c$ for some $k\in\{3,4\}$ and $\alpha,\beta\in\R$, then $c=0$.
  \end{theorem}

  The proof uses no compactness assumption. The standard Hopf metric discussed above shows why Chern flatness does not follow in this case.

  The remainder of the paper is organized as follows.
  Section~\ref{2} recalls the curvature identities and their expressions in a left-invariant unitary frame. 
  In Section~\ref{sec2}, we prove Theorem~\ref{cod} for Lie algebras with a $J$-invariant abelian ideal of real codimension two and derive Corollaries~\ref{aa} and~\ref{all} for almost abelian Lie algebras.
  We prove Theorem~\ref{nil} for nilpotent Lie algebras in Section~\ref{secNil} and Theorem~\ref{two} for two-step solvable Lie algebras with $J$-invariant derived algebra in Section~\ref{sec2step}.
  Section~\ref{secBTP} treats balanced and non-balanced Bismut torsion-parallel manifolds and proves Theorems~\ref{btpbalanced} and~\ref{btpnonbalanced}. 
  Section~\ref{secExamples} illustrates the results by examples, summarizes the coefficient ranges in Table~\ref{tab} and concludes with Questions~\ref{q:nil} and~\ref{q:two} on the second mixed curvature.

\section{Preliminaries}\label{2}
We first work on a Hermitian manifold $(M^n,g)$ with fundamental form $\omega$. 
The identities involving the two connections will also be used in Section~\ref{secBTP}. 
We then specialize to invariant metrics and express the curvature in terms of the Lie bracket.

Extend $g$ complex bilinearly. Let $e_1,\ldots,e_n$ be a local unitary frame of $T^{1,0}M$ with dual coframe $\varphi^1,\ldots,\varphi^n$. 
Write $\nabla$ for the Chern connection and $\nabla^b$ for the Bismut connection. 
Both preserve $g$ and $J$. 
The Chern torsion satisfies $T(X,\bar Y)=0$ for $X,Y\in T^{1,0}M$, while $g(T^b(\cdot,\cdot),\cdot)$ is a real three-form on the real tangent bundle.
We use the conventions of~\citep{CZ,ZZ2026} for the connection forms. In particular,
$$
 \nabla e_i=\sum_j\theta_{ij}e_j,\qquad
 T(e_i,e_j)=\sum_p T^p_{ij}e_p,\qquad
 \tau^p=\tfrac12\sum_{i,j}T^p_{ij}\varphi^i\wedge\varphi^j .
$$
Here $T^p_{ij}=-T^p_{ji}$. With $\varphi$ and $\tau$ regarded as columns, the structure equations and the Bianchi identities are
\begin{equation}\label{structure}
\begin{aligned}
 d\varphi&=-\theta^t\wedge\varphi+\tau,&
 d\theta&=\theta\wedge\theta+\Theta,\\
 d\tau&=-\theta^t\wedge\tau+\Theta^t\wedge\varphi,&
 d\Theta&=\theta\wedge\Theta-\Theta\wedge\theta .
\end{aligned}
\end{equation}
The superscript $t$ denotes transpose. The entries of $\tau$ and $\Theta$ have types $(2,0)$ and $(1,1)$, respectively. 
Our sign convention for curvature is
$$
 R(U,V)=[\nabla_U,\nabla_V]-\nabla_{[U,V]},\qquad
 R_{i\bar j}=R(e_i,\bar e_j)|_{T^{1,0}M}.
$$
Thus $R_{i\bar j p\bar q}=g(R_{i\bar j}e_p,\bar e_q)$ and $\Theta_{pq}=\sum_{i,j}R_{i\bar j p\bar q}\varphi^i\wedge\bar\varphi^j$.
For background on these conventions see~\citep{Kobayashi,Zheng}.

Use $\theta^b,\Theta^b,R^b$ for the corresponding Bismut quantities.
In a unitary frame the difference $\gamma=\theta^b-\theta$ is given by the Chern torsion~\citep[(2.2)--(2.4)]{ZZ2026}.
We have
\begin{equation}\label{gamma}
 \gamma_{ij}=\sum_s\big(T^j_{is}\varphi^s-
                  \ol{T^i_{js}}\,\bar\varphi^s\big),\qquad
 \Theta^b=d\theta^b-\theta^b\wedge\theta^b .
\end{equation}
In particular $T^b(e_i,e_j)=-T(e_i,e_j)$, and the mixed components of $T^b$ are determined by skew-symmetry of its three-form. 
Hence $\nabla^b T^b=0$ is equivalent to $\nabla^b T=0$.

We will need both a diagonal and a mixed component of the curvature comparison. 
Write $T^q_{ip;\bar j}$ for the $e_q$-component of $(\nabla^b_{\bar e_j}T)(e_i,e_p)$. 
Substituting $\theta^b=\theta+\gamma$ in \eqref{gamma} and taking the $(1,1)$ part gives the following identity
\citep[Lemma~2]{CZ}, \citep[(2.11)]{ZZ2026}.
\begin{equation}\label{compare}
\begin{aligned}
 R^b_{i\bar j p\bar q}-R_{i\bar j p\bar q}
  ={}&T^q_{ip;\bar j}+\ol{T^p_{jq;\bar i}}\\
     &+\sum_s\big(T^q_{is}\ol{T^p_{js}}-T^s_{ip}\ol{T^s_{jq}}
                  -T^j_{is}\ol{T^p_{qs}}-T^q_{ps}\ol{T^i_{js}}\big).
\end{aligned}
\end{equation}
The derivative terms vanish on a BTP manifold. 
Even without this hypothesis they vanish on the diagonal by skew-symmetry. 
In the notation $F(X)=R(X,\bar X,X,\bar X)=|X|^4H(X)$ we obtain
\begin{equation}\label{diagBismut}
 F(X)=R^b(X,\bar X,X,\bar X)
            +\sum_s\big|g(T(X,e_s),\bar X)\big|^2 .
\end{equation}

In a unitary frame we use
\begin{equation}\label{ric}
\begin{aligned}
 \Ric^{(1)}_{i\bar j}&=\sum_a R_{i\bar j a\bar a},&
 \Ric^{(2)}_{i\bar j}&=\sum_a R_{a\bar a i\bar j},\\
 \Ric^{(3)}_{i\bar j}&=\sum_a R_{i\bar a a\bar j},&
 \Ric^{(4)}_{i\bar j}&=\sum_a R_{a\bar j i\bar a}.
\end{aligned}
\end{equation}
The symmetry $\ol{R_{i\bar j p\bar q}}=R_{j\bar i q\bar p}$ makes the first two tensors Hermitian and the last two adjoint to each other.
Matrices of endomorphisms act on columns. 
Thus if $x,y$ are the columns of $X,Y$ and $s(X,\bar Y)=y^*Sx$, then $s_{i\bar j}=S_{ji}$, where $*$ denotes conjugate transpose.
We reserve $S$ for the endomorphism of $\Ric^{(2)}$. 
The distinction between the first two contractions also occurs in the study of Chern--Ricci curvature~\citep{BP,CCN} and of Hermitian curvature flows~\citep{LRV,ST}.

To compare the last two contractions with the first, let $\eta$ be Gauduchon's torsion form. 
With the normalization above,
$$
 \partial\omega^{n-1}=-\eta\wedge\omega^{n-1},\qquad
 \eta=\sum_i\eta_i\varphi^i,\qquad \eta_i=\sum_a T^a_{ai}.
$$
In particular, $g$ is balanced precisely when $\eta=0$.
The $(2,1)$ part of the first Bianchi identity in \eqref{structure} gives
$$
 R_{a\bar j i\bar p}-R_{i\bar j a\bar p}
       =-g\big((\nabla_{\bar e_j}T)(e_a,e_i),\bar e_p\big).
$$
Here $\nabla_{\bar e_j}$ is the Chern derivative. Setting $p=a$ and summing gives
\begin{equation}\label{riceta}
 \Ric^{(4)}_{i\bar j}=\Ric^{(1)}_{i\bar j}
       -(\nabla_{\bar e_j}\eta)(e_i),\qquad
 \Ric^{(3)}_{i\bar j}=\ol{\Ric^{(4)}_{j\bar i}} .
\end{equation}
In particular, on every balanced Hermitian manifold,
\begin{equation}\label{balancedRic}
 \Ric^{(3)}=\Ric^{(4)}=\Ric^{(1)}.
\end{equation}

The polynomial $F$ determines the symmetrization
$$
 \widehat R_{i\bar j p\bar q}
  =\tfrac14\big(R_{i\bar j p\bar q}+R_{p\bar j i\bar q}
              +R_{i\bar q p\bar j}+R_{p\bar q i\bar j}\big).
$$
For a sesquilinear form $A$, put
$$
 \mathcal P(A)_{i\bar j p\bar q}
   =A_{i\bar j}\delta_{pq}+A_{p\bar j}\delta_{iq}
     +A_{i\bar q}\delta_{pj}+A_{p\bar q}\delta_{ij}.
$$
Clearing the denominator in \eqref{def} and comparing coefficients of $x_i x_p\bar x_j\bar x_q$ yields the equivalence
\begin{equation}\label{allpolar}
 \mix\equiv c\quad\Longleftrightarrow\quad
 4\beta\widehat R+\alpha\mathcal P(\Ric^{(k)})=c\mathcal P(g).
\end{equation}
Here $\mathcal P(g)_{i\bar j p\bar q} =2(\delta_{ij}\delta_{pq}+\delta_{iq}\delta_{pj})$. 
This is the four-contraction version of~\citep[Lemma~1]{CZ}. 
The comparison is over $\C$, so it retains the imaginary part of the equation when $k=3,4$. 
In particular, writing $\rho_i=\Ric^{(k)}_{i\bar i}$, we have
$$
 \beta H(e_i)+\alpha\rho_i=c,\qquad
 4\beta\widehat R_{i\bar i p\bar p}
              +\alpha(\rho_i+\rho_p)=2c\quad(i\ne p).
$$

For $\beta\ne0$ set $r=\alpha/\beta$, $d=c/\beta$ and $Q=dg-r\Ric^{(k)}$. 
The scalar and polarized equations take the forms
\begin{align}
 F(x)&=|x|^2 Q(x,\bar x),\label{Q}\\
 4\widehat R_{i\bar j p\bar q}
  &=Q_{i\bar j}\delta_{pq}+Q_{p\bar j}\delta_{iq}
    +Q_{i\bar q}\delta_{pj}+Q_{p\bar q}\delta_{ij}.\label{polar}
\end{align}
Since $F$ is real, \eqref{Q} forces $Q$ to be Hermitian. 
For orthogonal unit vectors $u,v$, the coefficient of $|t|^2$ in $F(u+tv)$ is therefore $H(u)+H(v)$. 
Contracting $p,q$ in
\eqref{polar} gives
\begin{equation}\label{trace}
 \sum_{j=1}^4\Ric^{(j)}=(n+2)Q+(\tr Q)g.
\end{equation}
This trace will control the constant $d$. To detect flatness we will also use the divisibility of $F$ by $|x|^2$. 
The following observation is useful when the restriction of $F$ to a subspace is the squared modulus of a single quadratic.

\begin{lemma}\label{div}
  Let $p$ be a homogeneous holomorphic quadratic polynomial on $\mathbb C^m$, where $m\geq 2$.
  Suppose that
  $$
     |p(y)|^2=|y|^2q(y,\bar y)
  $$
  for some sesquilinear form $q$. Then $p\equiv 0$.
  \end{lemma}
  
  \begin{proof}
  By complexifying the polynomial identity, we may replace $\bar y$ by an independent variable $z$ and obtain
  $$
     p(y)\bar p(z)
     =\left(\sum_{i=1}^m y_i z_i\right)q(y,z),
  $$
  where $\bar p$ denotes the polynomial obtained by conjugating the coefficients of $p$.
  
  Suppose that $p\not\equiv 0$.
  After a unitary change of coordinates, we may assume that $p(e_1)\neq 0$.
  Since $m\geq 2$, taking
  $$
     y=e_1+te_2,\qquad z=te_1-e_2,
     \qquad t\in\mathbb C,
  $$
  gives
  $$
     p(e_1+te_2)\bar p(te_1-e_2)=0.
  $$
  However, the first factor has nonzero constant term $p(e_1)$, while the coefficient of $t^2$ in the second factor is $\overline{p(e_1)}\neq 0$.
  Thus neither factor is identically zero, a contradiction.
  \end{proof}

Let $(\g,J,g)$ be a real Lie algebra with an integrable complex structure and a compatible inner product. 
Its complexification is
$\g_\C=\g^{1,0}\oplus\g^{0,1}$, where
$\g^{1,0}=\{U-\sqrt{-1}JU:U\in\g\}$ is a complex Lie subalgebra.
We identify a unitary basis of $\g^{1,0}$ with the corresponding left-invariant frame on the Lie group. Following~\citep{CZ,GZ2023,LZ2022},
write
$$
 C^p_{ij}=\varphi^p([e_i,e_j]),\qquad
 D^p_{ij}=\bar\varphi^i([\bar e_p,e_j]).
$$
The brackets and the dual structure equations then read
\begin{align}
 [e_i,e_j]&=\sum_p C^p_{ij}e_p,\qquad
 [e_i,\bar e_j]=\sum_p\big(\ol{D^i_{pj}}e_p-D^j_{pi}\bar e_p\big),
 \label{invbracket}\\
 d\varphi^p&=-\tfrac12\sum_{i,j}C^p_{ij}\varphi^i\wedge\varphi^j
       -\sum_{i,j}\ol{D^i_{pj}}\,\varphi^i\wedge\bar\varphi^j .
 \label{invcoframe}
\end{align}

To keep track of the two types of indices in the mixed bracket, define $K_i e_j=[\bar e_i,e_j]^{1,0}$ and put
\begin{equation}\label{Kdef}
 (K_i)_{pj}=-\ol{D^j_{pi}},\qquad
 K_x=\sum_i\bar x_i K_i,\qquad
 L_x=(K_1x,\ldots,K_nx),\qquad w=\sum_iK_i e_i .
\end{equation}
Thus $K_x$ is antilinear in $x$ and $L_x$ is linear in $x$.
In particular $[x,\bar y]=-K_yx+\ol{K_xy}$. 
If $C_i e_j=[e_i,e_j]$ and $L_i=L_{e_i}$, the adjoint maps on $\g_\C$ are
$$
 U_i=\ad_{e_i}=\begin{pmatrix}C_i&-L_i\\0&\ol{K_i}\end{pmatrix},
 \qquad
 V_j=\ad_{\bar e_j}=\begin{pmatrix}K_j&0\\-\ol{L_j}&\ol{C_j}\end{pmatrix}.
$$
The equations $d^2\varphi^p=0$ and their conjugates express the Jacobi identity. 
In block form they are
\begin{equation}\label{blockJacobi}
 [U_i,U_j]=\sum_p C^p_{ij}U_p,\qquad
 [U_i,V_j]=\sum_p\big(\ol{D^i_{pj}}U_p-D^j_{pi}V_p\big)
\end{equation}
and their conjugates. The trace of $U_i$ also gives
$$
 \g\ \text{is unimodular}\quad\Longleftrightarrow\quad
 \sum_p(C^p_{pi}+D^p_{pi})=0\quad\text{for all }i .
$$

Since the mixed torsion vanishes, $\nabla_{\bar e_i}e_j=K_i e_j$.
Metric compatibility then gives $\nabla_{e_i}e_j=-K_i^*e_j$.
Equivalently, the forms in \eqref{structure} are determined by
$$
 \theta_{ij}=\sum_s\big(D^j_{is}\varphi^s-\ol{D^i_{js}}\bar\varphi^s\big),
 \qquad T^p_{ij}=-C^p_{ij}-D^p_{ij}+D^p_{ji}.
$$
Inserting these connection matrices into the definition of $R$ and using \eqref{invbracket}, we obtain
\begin{align}
 R_{i\bar j}
   &=[K_j,K_i^*]-\sum_a\big((K_j)_{ai}K_a^*+\ol{(K_i)_{aj}}K_a\big),
     \label{R}\\
 S&=\sum_i[K_i,K_i^*]-K_w^*-K_w.\label{S}
\end{align}
In components, \eqref{R} and its diagonal specialization read~\citep{CZ,LZ2022}
$$
\begin{aligned}
 R_{i\bar j p\bar q}&=\sum_s\big(
    D^s_{pi}\ol{D^s_{qj}}-D^q_{si}\ol{D^p_{sj}}
    -D^j_{si}\ol{D^p_{qs}}-\ol{D^i_{sj}}D^q_{ps}\big),\\
 R_{i\bar i p\bar p}&=\sum_s\big(
    |D^s_{pi}|^2-|D^p_{si}|^2-2\re(D^i_{si}\ol{D^p_{ps}})\big).
\end{aligned}
$$
Pairing $R(x,\bar x)x$ with $\bar x$ in \eqref{R} gives
\begin{equation}\label{H}
 F(x)=|K_x^*x|^2-|K_x x|^2-2\re(x^*K_{K_x x}x).
\end{equation}
The conjugation in $K_{K_x x}$ will matter in Section~\ref{sec2}.

We will use the next trace identity with $\va=\g$ in Section~\ref{secNil} and with $\va=\g'$ in Section~\ref{sec2step}.

\begin{lemma}\label{cross}
Suppose $[\g^{1,0},\g^{0,1}]\subseteq\va_\C$ for a $J$-invariant ideal $\va$ and the $\g^{1,0}$ diagonal block of $\ad_Z$ has trace zero for every $Z\in\va_\C$. Then
$$
 \Ric^{(1)}=0,\qquad \Ric^{(3)}(x,\bar y)=-y^*K_x^* w,\qquad
 \tr\Ric^{(3)}=\tr\Ric^{(4)}=-|w|^2 .
$$
\end{lemma}
\begin{proof}
If $z\in\va^{1,0}$ then $\tr K_z=0$. Both components of $[x,\bar y]$ lie in $\va_\C$, so tracing \eqref{R} gives $\Ric^{(1)}=0$. 
In $\sum_a R_{x\bar a}e_a$ the term $\sum_a K_a K_x^*e_a$ cancels the last term of \eqref{R} after interchanging the two summation indices. 
Pairing with $\bar y$ leaves
$$
 -y^*K_x^*w-\tr(L_x\ol{L_y}).
$$
By \eqref{blockJacobi}, the trace of the upper left block of $[\ad_x,\ad_{\bar y}]$ is both $\tr(L_x\ol{L_y})$ and the trace of the corresponding block of $\ad_{[x,\bar y]}$. 
The latter vanishes by hypothesis. Tracing the remaining term gives $-\sum_a(K_a e_a)^*w=-|w|^2$, and \eqref{riceta} gives the fourth trace.
\end{proof}

\section{Lie algebras with a \texorpdfstring{$J$}{J}-invariant abelian ideal of real codimension two}\label{sec2}
The proof of Theorem~\ref{cod} has two steps. We first solve the mixed curvature equation when a single matrix determines the Chern curvature. 
We then use the Jacobi identity and \eqref{Q} to show that, in a frame adapted to $\va$, all curvature matrices except $R_{1\bar1}$ vanish. 
The remaining matrix determines the exceptional ratios and constrains the Lie bracket.

\subsection{The mixed curvature equation for a single matrix}\label{sub:single}
Suppose that $R_{i\bar j}=0$ for $(i,j)\ne(1,1)$ in a unitary frame. 
Then $S=R_{1\bar1}$. Write $\Pi=e_1e_1^*$ for the orthogonal projection onto $\C e_1$. 
From $R_{i\bar j p\bar q}=\delta_{i1}\delta_{j1}e_q^*Se_p$ and \eqref{ric} we obtain
\begin{equation}\label{single}
\begin{aligned}
 \Ric^{(1)}&=(\tr S)\Pi, & \Ric^{(2)}&=S,\\
 \Ric^{(3)}&=S\Pi,       & \Ric^{(4)}&=\Pi S.
\end{aligned}
\end{equation}
Moreover, $F(x)=|x_1|^2x^*Sx$. The following criterion applies to any Chern curvature tensor of this form.

\begin{proposition}\label{rank}
Suppose that $n\ge2$ and $R_{i\bar j}=0$ whenever $(i,j)\ne(1,1)$.
Let $\alpha,\beta\in\R$ with $\beta\ne0$. Then $\mix$ is constant if and only if the corresponding condition below holds for some $a\in\R$.
$$
\begin{cases}
 S=aI_n,\quad (n\alpha+\beta)a=0, & k=1,\\[2pt]
 S=0, & k=2,\\[2pt]
 S=aI_n,\quad (\alpha+\beta)a=0, & k=3,4.
\end{cases}
$$
In each case the constant is zero.
\end{proposition}
\begin{proof}
If $\mix\equiv c$, then by \eqref{Q},
$$
 |x_1|^2x^*Sx=|x|^2Q(x,\bar x).
$$
As a polynomial in the real and imaginary parts of $x$, the positive definite quadratic $|x|^2$ is irreducible over $\R$.
Since $n\ge2$, it is relatively prime to $|x_1|^2$. Thus it divides $x^*Sx$, so $S=aI_n$ for some $a\in\R$.

For $S=aI_n$ and a unit vector $x$, put $t=|x_1|^2$.
Equation~\eqref{single} gives
$$
 \mix(x)=\begin{cases}
 (n\alpha+\beta)at, & k=1,\\[2pt]
 \alpha a+\beta at, & k=2,\\[2pt]
 (\alpha+\beta)at, & k=3,4.
 \end{cases}
$$
As $t$ ranges over $[0,1]$, each expression is constant precisely when the coefficient of $t$ vanishes. 
For $k=2$ this forces $a=0$ since $\beta\ne0$.
\end{proof}

\subsection{Adapted frames and curvature identities}\label{sub:adapted}
Let $(\g,J,g)$ be a Hermitian Lie algebra of complex dimension $n\ge2$ and let $\va$ be a $J$-invariant abelian ideal of real codimension two.
Set $V=\va^{1,0}$ and $m=n-1$. Choose a unit vector $e$ such that $\g^{1,0}=\C e\oplus V$ is an orthogonal decomposition.
The quotient $\g/\va$ may be nonabelian. We shall show that \eqref{Q} forces $K_y=0$ for every $y\in V$. 
This will reduce the proof of Theorem~\ref{cod} to Proposition~\ref{rank}.

We use the adapted basis of \citep{GZ2023,LZ2025} with the following matrix convention. 
After multiplying $e$ by a complex number of modulus one, we may write
$$
 [\bar e,e]=\lambda(e-\bar e)+v-\bar v,
 \qquad \lambda\ge0,\quad v\in V.
$$
Fix a unitary basis of $V$ and identify vectors with their coordinate columns. 
Since $\va$ is an ideal and $\g^{1,0}$ is a subalgebra, there are complex $m\times m$ matrices $P,A,C$ such that
$$
 [e,y]=Py,\qquad [\bar e,y]=Ay-\bar C y,\qquad
 [e,\bar y]=-C\bar y+\bar A\bar y
 \quad (y\in V).
$$
Here $\bar C y\in\bar V$ and $C\bar y\in V$.
Since $\va$ is abelian, $K_y$ vanishes on $V$, while $K_y e=[\bar y,e]^{1,0}=C\bar y$. Thus
\begin{equation}\label{Kcod}
 K_e=\begin{pmatrix}\lambda&0\\ v&A\end{pmatrix},
 \qquad K_y=\begin{pmatrix}0&0\\ C\bar y&0\end{pmatrix}.
\end{equation}

On $\va_{\C}=V\oplus\bar V$, the restrictions of $\ad_{\bar e}$ and $\ad_e$ are represented, respectively, by
$$
 \begin{pmatrix}A&0\\ -\bar C&\bar P\end{pmatrix},
 \qquad
 \begin{pmatrix}P&-C\\ 0&\bar A\end{pmatrix}.
$$
By the Jacobi identity their commutator is the restriction of $\ad_{[\bar e,e]}$. 
Since $v-\bar v$ acts trivially on $\va_{\C}$, this restriction equals $\lambda(\ad_e-\ad_{\bar e})|_{\va_{\C}}$.
Comparing the two upper blocks gives
\begin{equation}\label{jac}
 [A,P]-C\bar C=\lambda(P-A),\qquad
 AC-C\bar P=\lambda C.
\end{equation}
For $u\in\va_{\C}$, $\ad_u$ maps $\g_{\C}$ into $\va_{\C}$ and vanishes on $\va_{\C}$, so its trace is zero. 
It therefore suffices to test unimodularity on $e$ and $\bar e$.
The trace of $\ad_e$ on the quotient is $\lambda$, and its trace on $\va_{\C}$ is $\tr P+\ol{\tr A}$. 
The condition for $\bar e$ is the conjugate of that for $e$. Hence $\g$ is unimodular if and only if
\begin{equation}\label{unim}
 \lambda+\tr P+\ol{\tr A}=0.
\end{equation}

For $x=ze+y$, where $z\in\C$ and $y\in V$, we have $K_x=\bar z K_e+K_y$. By \eqref{Kcod},
\begin{equation}\label{product}
\begin{aligned}
 K_x x&=\binom{\lambda|z|^2}{|z|^2v+\bar z Ay+zC\bar y},\\
 K_x^*x&=\binom{\lambda|z|^2+zv^*y+y^tC^*y}{zA^*y}.
\end{aligned}
\end{equation}
Taking $x=e$ and $x=y$ in \eqref{H}, respectively, we obtain
$$
 h:=H(e)=-2\lambda^2-|v|^2,\qquad F(y)=|y^tC^*y|^2.
$$
If $m\ge2$, then \eqref{Q} and Lemma~\ref{div} imply that $y^tC^*y=0$ for every $y\in V$. 
Equivalently, $C^t=-C$.
In this case \eqref{Q} also gives $Q|_V=0$.
We first work under the skew-symmetry assumption and return to $m=1$ below.

\begin{lemma}\label{skew}
Suppose that $C^t=-C$ and that \eqref{Q} holds. Then
\begin{equation}\label{M}
 A^*v=0,\qquad
 M:=vv^*+[A,A^*]-\lambda(A+A^*)+CC^*=hI_m.
\end{equation}
Moreover, relative to $\C e\oplus V$,
\begin{equation}\label{Scod}
 S=\begin{pmatrix}
 h-\|C\|^2&(-A^*v-C\bar v)^*\\
 -A^*v-C\bar v&M
 \end{pmatrix}.
\end{equation}
\end{lemma}

\begin{proof}
Put $x=e+y$. Since $y^tC^*y=0$, \eqref{product} gives
\begin{align*}
 |K_x^*x|^2&=|\lambda+v^*y|^2+|A^*y|^2,\\
 |K_xx|^2&=\lambda^2+|v+Ay+C\bar y|^2,\\
 x^*K_{K_xx}x
 &=\lambda(\lambda+v^*y+y^*Ay)
   +y^*C(\bar v+\bar A\bar y+\bar C y).
\end{align*}
In the last line we used the conjugate linearity of $u\mapsto K_u$.
On substituting into \eqref{H}, the linear terms involving $C$ cancel because $v^*C\bar y=-y^*C\bar v$. 
The terms involving only $\bar y$ to degree two vanish because
$$
 y^*(A^*C+C\bar A)\bar y=0,
$$
as the matrix in parentheses is skew-symmetric. The conjugate terms vanish as well.
Using $C\bar C=-CC^*$ and $|C\bar y|^2=y^*CC^*y$, we obtain
$$
 F(e+y)=h-2\re(v^*Ay)+y^*My.
$$
Now $Q(e,\bar e)=h$ and $Q|_V=0$. For fixed $y\in V$ and real $t$, equation \eqref{Q} becomes
$$
 h-2t\re(v^*Ay)+t^2y^*My
 =(1+t^2|y|^2)\bigl(h+2t\re Q(y,\bar e)\bigr).
$$
The cubic coefficient gives $\re Q(y,\bar e)=0$ for all $y$.
The linear coefficient then gives $\re(v^*Ay)=0$.
Replacing $y$ by $\sqrt{-1}\,y$ shows that $v^*Ay=0$ for every $y$.
Finally, the quadratic coefficient gives $y^*My=h|y|^2$.
Since $M$ is Hermitian, this proves \eqref{M}.

To compute $S$, let $u_1,\ldots,u_m$ be the chosen basis of $V$.
By \eqref{Kcod},
\begin{align*}
 [K_e,K_e^*]&=
 \begin{pmatrix}
 -|v|^2&(\lambda v-A^*v)^*\\
 \lambda v-A^*v&vv^*+[A,A^*]
 \end{pmatrix},\\
 \sum_{j=1}^m[K_{u_j},K_{u_j}^*]
 &=\begin{pmatrix}-\|C\|^2&0\\0&CC^*\end{pmatrix}.
\end{align*}
Here $w=K_e e=\lambda e+v$, so $K_w=\lambda K_e+K_v$.
Subtracting $K_w+K_w^*$ from the sum above gives \eqref{Scod} by \eqref{S}.
\end{proof}

\begin{proposition}\label{uni}
Suppose that $\g$ is unimodular and $C^t=-C$.
If \eqref{Q} holds, then $g$ is Chern-flat.
\end{proposition}

\begin{proof}
Taking the trace of the first identity in \eqref{jac} and using $C\bar C=-CC^*$ and \eqref{unim}, we obtain
$$
 \|C\|^2=\lambda\tr(P-A)
 =-\lambda^2-2\lambda\re\tr A.
$$
On the other hand, taking the trace in \eqref{M} gives
$$
 |v|^2-2\lambda\re\tr A+\|C\|^2
 =-2m\lambda^2-m|v|^2.
$$
Eliminating $-2\lambda\re\tr A$ yields
$$
 (2m+1)\lambda^2+(m+1)|v|^2+2\|C\|^2=0.
$$
Thus $\lambda=0$, $v=0$ and $C=0$. By \eqref{M}, $[A,A^*]=0$.
Only $K_e$ can be nonzero, and its image lies in $V$.
Hence all correction terms in \eqref{R} vanish, and the only remaining commutator $[K_e,K_e^*]$ is zero.
\end{proof}

\subsection{Vanishing of \texorpdfstring{$C$}{C}}\label{sub:vanish}
We now show that $C=0$ without assuming unimodularity.
We record a consequence of \eqref{M} that will also be used in the proof of Theorem~\ref{cod}. 
Suppose that $\lambda>0$.
For any unit eigenvector $x$ of $A$ with $Ax=\mu x$, we have
$$
 x^*[A,A^*]x=|A^*x|^2-|\mu|^2\ge0,
$$
since $|x^*A^*x|=|\mu|$. Evaluating \eqref{M} on $x$ gives
\begin{equation}\label{codbound}
 2\lambda\re\mu
 =-h+|v^*x|^2+x^*[A,A^*]x+|C^*x|^2
 \ge 2\lambda^2+|v|^2.
\end{equation}
Thus every eigenvalue of $A$ has real part at least $\lambda$.
In particular, $A$ is invertible, so $A^*v=0$ implies $v=0$.

\begin{proposition}\label{no}
Suppose that $C^t=-C$. If \eqref{Q} holds for a Hermitian form $Q$, then $C=0$.
\end{proposition}

\begin{proof}
Suppose that $C\ne0$. Taking the trace of the first identity in \eqref{jac} gives
$$
 \lambda\tr(P-A)=\|C\|^2>0.
$$
Hence $\lambda>0$. By \eqref{codbound} and the observation above, $v=0$ and $h=-2\lambda^2$.

Let $U=\operatorname{im}C$ and $s=\dim_{\C}U>0$.
The identity $AC=C(\bar P+\lambda I_m)$ shows that $A$ preserves $U$. 
Choose a unitary basis adapted to $V=U\oplus U^\perp$.
Under a unitary change of basis $T$, the matrix $C$ becomes $T^*C\bar T$, so it remains skew-symmetric. 
Its lower block row vanishes by the definition of $U$, and hence its right block column vanishes as well. Thus
$$
 A=\begin{pmatrix}A_1&B\\0&A_2\end{pmatrix},\qquad
 C=\begin{pmatrix}C_1&0\\0&0\end{pmatrix},
$$
where $C_1$ is invertible since $\operatorname{rank}C=s$.

We claim that $B=0$. If $s=m$, there is nothing to prove.
Otherwise, the lower right block of \eqref{M} is
$$
 [A_2,A_2^*]-B^*B-\lambda(A_2+A_2^*)
 =-2\lambda^2 I_{m-s}.
$$
Since $A$ is block upper triangular, every eigenvalue of $A_2$ is an eigenvalue of $A$. 
Thus \eqref{codbound} gives $\re\tr A_2\ge(m-s)\lambda$. 
Taking the trace of the block identity now yields
$$
 \|B\|^2=2\lambda\bigl((m-s)\lambda-\re\tr A_2\bigr)\le0.
$$
This proves the claim.

Let $P_1$ denote the upper left $s\times s$ block of $P$.
Since $A$ is now block diagonal, the upper left blocks of \eqref{jac} give
$$
 [A_1,P_1]+C_1C_1^*=\lambda(P_1-A_1),\qquad
 C_1^{-1}A_1C_1=\bar P_1+\lambda I_s.
$$
Taking real parts of the traces, we obtain
$$
 \|C_1\|^2=\lambda\re\tr(P_1-A_1)=-s\lambda^2<0,
$$
a contradiction.
\end{proof}

When $m=1$, the identity $|y^tC^*y|^2=|C|^2|y|^4$ shows why Lemma~\ref{div} does not apply. We instead compare the coefficients of $y$ and $\bar y$ in \eqref{Q} along the affine line $e+V$.

\begin{lemma}\label{dim2}
If $m=1$ and \eqref{Q} holds, then $C=0$.
\end{lemma}

\begin{proof}
Suppose that $C\ne0$. Rotating the unit basis vector of $V$, we may assume that $C=b>0$. Since $A$ and $P$ are scalars, \eqref{jac} becomes
$$
 -b^2=\lambda(P-A),\qquad A-\bar P=\lambda.
$$
The first equality implies $\lambda>0$ and $P-A\in\R$.
The second implies that the imaginary parts of $A$ and $P$ are opposite. 
Hence both are real. Writing $A=a$, we obtain $P=a-\lambda$ and $b=\lambda$.

Identify $y,v\in V$ with their complex coordinates.
For $x=e+y$, the three terms in \eqref{H} are determined by
\begin{align*}
 |K_x^*x|^2&=|\lambda+\bar v y+by^2|^2+a^2|y|^2,\\
 |K_xx|^2&=\lambda^2+|v+ay+b\bar y|^2,\\
 x^*K_{K_xx}x&=\lambda(\lambda+\bar v y+a|y|^2)
             +b\bar y(\bar v+a\bar y+by).
\end{align*}
Expanding and grouping terms of the same degree gives
\begin{align*}
 F(e+y)={}&h-2\re\bigl((a\bar v+2bv)y\bigr)
       +(|v|^2-3b^2-2\lambda a)|y|^2\\
 &+2b(\lambda-2a)\re(y^2)
       +2b\re(vy)|y|^2+b^2|y|^4.
\end{align*}
Since $Q|_V=b^2g|_V$, equation \eqref{Q} requires
$$
 F(e+y)=(1+|y|^2)\bigl(h+2\re(qy)+b^2|y|^2\bigr)
$$
for some $q\in\C$. 
There is no $y^2$ term on the right, so $a=\lambda/2=b/2$. 
Comparing the linear and cubic terms gives
$$
 q=-(a\bar v+2bv)=bv.
$$
Thus $a\bar v=-3bv$. Taking absolute values and using $a=b/2$ gives $v=0$. 
The coefficient of $|y|^2$ in the expansion is then $-4b^2$, whereas the factored expression gives $h+b^2=-b^2$. 
This contradicts $b>0$.
\end{proof}

\subsection{Classification and compact quotients}\label{sub:classification}
\proofref{cod}
First assume that $\mix\equiv c$. Then \eqref{Q} holds with $Q=dg-r\Ric^{(k)}$. 
If $m\ge2$, Lemma~\ref{div} gives $C^t=-C$ as shown above. 
If $m=1$, Lemma~\ref{dim2} gives $C=0$.
Thus Proposition~\ref{uni} proves Chern flatness in the unimodular case, and Proposition~\ref{no} gives $C=0$ in all cases.

It follows from \eqref{Kcod} that $K_y=0$ for $y\in V$ and $K_e(V)\subseteq V$. In \eqref{R}, only the coefficient of $K_e$ or $K_e^*$ can contribute to the sum, and this coefficient vanishes whenever either curvature index lies in $V$.
Consequently the only possibly nonzero curvature matrix is $R_{e\bar e}=S$. 
Proposition~\ref{rank} now gives $c=0$ for all four contractions and $S=0$ for $k=2$. In the latter case $R=0$.

Suppose now that $R\ne0$.
By Proposition~\ref{rank}, the only possibilities are
$$
 k=1,\quad n\alpha+\beta=0,
 \qquad\text{or}\qquad
 k\in\{3,4\},\quad \alpha+\beta=0.
$$
Since $C=0$, equations \eqref{M} and \eqref{Scod} give $S=hI_n$.
Hence $h<0$. If $\lambda=0$, taking the trace in \eqref{M}
would give $|v|^2=mh<0$. Thus $\lambda>0$, and \eqref{codbound} implies that $A$ is invertible. 
It follows that $v=0$, so \eqref{M} reduces to
$$
 [A,A^*]=\lambda(A+A^*)-2\lambda^2 I_m.
$$
By cyclicity of the trace, $[A,A^*]$ has zero trace pairing with each of $I_m,A,A^*$. 
Multiplying the last identity by $[A,A^*]$ and taking the trace therefore gives
$$
 \|[A,A^*]\|^2=\tr([A,A^*]^2)=0,
$$
where we used that $[A,A^*]$ is Hermitian. 
Thus $A$ is normal and $A+A^*=2\lambda I_m$. In particular, $D=A-\lambda I_m$ satisfies $D^*=-D$.

Choose a unitary basis in which $A$ is diagonal with entries $\mu_1,\ldots,\mu_m$. 
Then $\re\mu_j=\lambda$ for every $j$.
Since $C=0$, the first equation in \eqref{jac} reads $[A,P-A]=\lambda(P-A)$, or entrywise,
$$
 (\mu_i-\mu_j-\lambda)(P-A)_{ij}=0.
$$
The first factor has real part $-\lambda<0$, so $P=A$.
Hence $[e-\bar e,y]=0$ for every $y\in V$, and the same holds on $\bar V$ by conjugation. 
Thus the real hyperplane
$$
 \va\oplus\R\sqrt{-1}(e-\bar e)
$$
is abelian. It is an ideal because $\va$ is an ideal and $[e+\bar e,\sqrt{-1}(e-\bar e)]=2\lambda\sqrt{-1}(e-\bar e)$.
This proves that $\g$ is almost abelian.

Conversely, if $g$ is Chern-flat, then $\mix\equiv0$.
The data in case~(ii) satisfy \eqref{jac} and give $\lambda+\tr P+\ol{\tr A}=(2n-1)\lambda>0$ in \eqref{unim}.
Writing $e_1=e$, we obtain from \eqref{Kcod} that $K_1=\operatorname{diag}(\lambda,A)$ and $K_j=0$ for $j>1$. 
Since $A=\lambda I_m+D$ with $D^*=-D$, $K_1$ is normal and $K_1+K_1^*=2\lambda I_n$. 
Thus \eqref{R} gives
$$
 R_{1\bar1}=[K_1,K_1^*]-\lambda(K_1+K_1^*)=-2\lambda^2 I_n\ne0,
 \qquad R_{i\bar j}=0\quad\text{for }(i,j)\ne(1,1).
$$
By Proposition~\ref{rank}, $\mix$ is constant precisely for the choices of $k,\alpha,\beta$ in~(ii), and the constant is zero.
\end{proof}

\begin{corollary}\label{compact}
Let $\Gamma\backslash G$ be a compact quotient equipped with a Hermitian structure induced by a left-invariant one on $G$.
Suppose that $\g$ has complex dimension $n\ge2$ and admits a $J$-invariant abelian ideal of real codimension two.
If $\mix\equiv c$ for some $k\in\{1,2,3,4\}$ and $\alpha,\beta\in\R$ with $\beta\ne0$, then $g$ is Chern-flat.
In particular, all four mixed curvatures vanish identically.
\end{corollary}

\begin{proof}
Every left-invariant real vector field $U$ on $G$ descends to $\Gamma\backslash G$. 
Evaluating the Lie derivative of the invariant volume form on a left-invariant frame gives $\operatorname{div}U=-\tr(\ad_U)$, a constant. 
Hence
$$
 0=\int_{\Gamma\backslash G}\operatorname{div}U\,dV_g
 =-\tr(\ad_U)\operatorname{Vol}_g(\Gamma\backslash G).
$$
Thus $\g$ is unimodular. Theorem~\ref{cod} gives $R=0$, and all four mixed curvatures vanish by definition.
\end{proof}

\subsection{Almost abelian Lie algebras}\label{AaL}
The two corollaries follow from the same construction of a $J$-invariant abelian ideal. 
For the Riemannian and Bismut analogues under unimodularity, see Guo and Zhang~\citep[Theorems~1 and~2]{GZ2026a}.

\begin{proof}[Proof of Corollaries~\ref{aa} and~\ref{all}]
Let $\mathfrak b$ be an abelian ideal of real codimension one and choose a unit vector $E\perp\mathfrak b$. 
Then $JE\in\mathfrak b$ and
$$
 \va=\mathfrak b\cap J\mathfrak b
     =\operatorname{span}_{\R}\{E,JE\}^{\perp}
$$
is a $J$-invariant abelian subalgebra of real codimension two.
For $Y\in\va$, the vectors $JE,Y,JY$ lie in $\mathfrak b$.
The integrability of $J$ therefore gives
$$
 [E,JY]=J[E,Y].
$$
Since $[E,Y]$ and $[E,JY]$ both lie in $\mathfrak b$, we have $[E,Y]\in\va$. 
Also $[\mathfrak b,\va]=0$, so $\va$ is an ideal. 
Theorem~\ref{cod} now gives $c=0$. 
Its nonflat alternative is excluded by $k=2$ in Corollary~\ref{aa} and by unimodularity in Corollary~\ref{all}. Hence $R=0$ in both cases.
\end{proof}

We next express Chern flatness and the k\"ahler condition in terms of the same bracket data. With $E$ and $\va$ as above, put $e_1=(E-\sqrt{-1}JE)/\sqrt2$ and $V=\va^{1,0}$. 
Since $\ad_E|_{\va}$ commutes with $J$ and $[JE,\va]=0$, we have
\begin{equation}\label{br}
\begin{aligned}
 [\bar e_1,e_1]&=\lambda(e_1-\bar e_1)+v-\bar v,\\
 [\bar e_1,y]&=[e_1,y]=Ay,\qquad y\in V.
\end{aligned}
\end{equation}
Here $\lambda\in\R$, $v\in V$ and $A\in M_{n-1}(\C)$, as in~\citep{AL,FP,GZ2023}. 
Reversing $E$ if necessary gives the normalization $\lambda\ge0$ of Section~\ref{sub:adapted}.
In this frame $P=A$ and $C=0$, so the unimodularity condition \eqref{unim} reduces to $\lambda+2\re\tr A=0$. 
By \eqref{Kcod},
$$
 K_1=\begin{pmatrix}\lambda&0\\v&A\end{pmatrix},
 \qquad K_j=0\quad (j>1).
$$
It follows from \eqref{R} that the only possibly nonzero curvature matrix is
\begin{equation}\label{aaS}
\begin{aligned}
 R_{1\bar1}=S
 &=[K_1,K_1^*]-\lambda(K_1+K_1^*)\\
 &=\begin{pmatrix}
 -2\lambda^2-|v|^2 & -v^*A\\
 -A^*v & vv^*+[A,A^*]-\lambda(A+A^*)
 \end{pmatrix}.
\end{aligned}
\end{equation}

\begin{remark}\label{rem:aa-unimodular}
In Corollary~\ref{all}, unimodularity serves only to rule out a nonzero scalar matrix $S$. 
By Proposition~\ref{rank}, even without unimodularity, constancy of $\mix$ with $\beta\ne0$ forces $S=0$ for $k=2$. 
For the other three contractions the same conclusion holds except possibly at the two ratios
$$
 \beta=-n\alpha\quad(k=1),\qquad
 \beta=-\alpha\quad(k=3,4).
$$
Example~\ref{exception} realizes both exceptions on a non-unimodular almost abelian Lie algebra.
\end{remark}

\begin{corollary}\label{cor:aa-flat}
For an almost abelian Hermitian Lie algebra with brackets \eqref{br}, the following statements hold.
\begin{enumerate}
 \item[(i)] The metric $g$ is Chern-flat if and only if
 $\lambda=0$, $v=0$ and $[A,A^*]=0$.
 \item[(ii)] The metric $g$ is \ka{} if and only if
 $v=0$ and $A+A^*=0$.
\end{enumerate}
\end{corollary}
\begin{proof}
If $S=0$, the upper left entry of \eqref{aaS} gives $\lambda=0$ and $v=0$. 
The lower right block then gives $[A,A^*]=0$. Conversely, these three conditions give $S=0$.

For $y\in V$, the connection formulas in Section~\ref{2} give $\nabla_{e_1}y=-(v^*y)e_1-A^*y$ and $\nabla_y e_1=0$.
Using \eqref{br} and the abelianity of $\va$, we obtain for $y,y_1,y_2\in V$
$$
 T(e_1,y)=-(v^*y)e_1-(A+A^*)y,\qquad T(y_1,y_2)=0.
$$
Thus $T=0$ precisely when $v=0$ and $A+A^*=0$.
\end{proof}

In particular, Chern flatness forces $A$ to be normal. On a nilpotent Lie algebra this determines $A$ completely.

\begin{corollary}\label{cor:aa-nil}
Let $(\g,J,g)$ be a nilpotent almost abelian Hermitian Lie algebra of complex dimension $n\ge2$. 
If $\mix$ is constant for some $k\in\{1,2,3,4\}$ and $\alpha,\beta\in\R$ with $\beta\ne0$, then $\g$ is abelian.
\end{corollary}
\begin{proof}
Since $\g$ is nilpotent, it is unimodular. Corollary~\ref{all} gives Chern flatness, so Corollary~\ref{cor:aa-flat} gives $\lambda=0$, $v=0$ and $[A,A^*]=0$. 
By \eqref{br}, $\ad_E|_V=\sqrt2 A$, so $A$ is also nilpotent. 
A normal nilpotent matrix is zero, and all brackets in \eqref{br} vanish.
\end{proof}

Conversely, if $\g$ is abelian, all four mixed curvatures vanish identically.

\section{Nilpotent Lie algebras}\label{secNil}

Let $(\g,J,g)$ be a nilpotent Hermitian Lie algebra.
We first choose a unitary frame in which the matrices $K_i$ are strictly lower triangular. 
This gives opposite signs for the first and last diagonal entries of $S$ and allows us to show that the rows of the $K_i$ vanish successively.

By Salamon's theorem \citep[Theorem 1.3]{Salamon}, there is a $(1,0)$-coframe such that $d\varphi^a$ belongs to the exterior ideal generated by $\varphi^1,\ldots,\varphi^{a-1}$ for each $a$. 
Applying Gram--Schmidt in this order preserves each initial span and hence this property.
Let $e_1,\ldots,e_n$ be the dual frame of the resulting unitary coframe.
Writing $[e_b,e_c]=\sum_a C^a_{bc}e_a$, we have
$$
 d\varphi^a=-\tfrac12\sum_{b,c}C^a_{bc}\varphi^b\wedge\varphi^c
 +\sum_{i,b}(K_i)_{ab}\varphi^b\wedge\bar\varphi^i .
$$
Indeed, $d\varphi^a(e_b,\bar e_i)=\varphi^a([\bar e_i,e_b])=(K_i)_{ab}$.
In each nonzero mixed term the only $(1,0)$-factor is $\varphi^b$, so $b<a$. 
Thus
$$
 (K_i)_{ab}=0\quad\text{whenever }a\le b .
$$
There is no corresponding restriction on $i$ in general.
For nilpotent complex structures one can also require $i<a$ in every nonzero mixed term \citep{CFGU,Ugarte,ZZ2019}.

Expanding \eqref{S} in this frame gives
\begin{equation}\label{full}
\begin{aligned}
 S_{ab}
 &=\sum_{i,p}\big((K_i)_{ap}\ol{(K_i)_{bp}}
       -\ol{(K_i)_{pa}}(K_i)_{pb}\big)\\
 &\quad-\sum_p\big(w_p\ol{(K_p)_{ba}}+\bar w_p(K_p)_{ab}\big).
\end{aligned}
\end{equation}
Since $K_x$ has zero diagonal for every $x$, the last sum in \eqref{full} vanishes for $a=b$, as does the last term of \eqref{H} for $x=e_j$. 
Hence
\begin{equation}\label{diag}
 S_{jj}=\sum_i\big(|K_i^*e_j|^2-|K_i e_j|^2\big),\qquad
 H(e_j)=|K_j^*e_j|^2-|K_j e_j|^2 .
\end{equation}
Here $|K_i^*e_j|$ and $|K_i e_j|$ are the norms of the $j$th row and column of $K_i$, respectively. 
In particular, $K_i^*e_1=K_i e_n=0$, so $S_{11}\le0\le S_{nn}$.
Summing \eqref{diag} over $j$ gives $\tr S=0$.

We may also apply Lemma~\ref{cross} with $\va=\g$.
Indeed, for $x\in\g^{1,0}$ the restriction of $\ad_x$ to $\g^{1,0}$ is nilpotent, while the $(1,0)$-diagonal block of $\ad_{\bar x}$ is $K_x$. 
Both have trace zero.

\begin{proposition}\label{ein}
If $S=\mu I$, then $\mu=0$ and $K_i=0$ for every $i$.
In particular, the metric is Chern-flat if and only if $[\g^{1,0},\g^{0,1}]=0$.
\end{proposition}
\begin{proof}
Since $n\mu=\tr S=0$, we have $S=0$. We prove by descending induction on $j$ that the $j$th row of every $K_i$ vanishes.
For $j=n$, the last column of each $K_i$ is zero, so
$$
 0=S_{nn}=\sum_i|K_i^*e_n|^2 .
$$
Thus every last row is zero. Now suppose that rows $j+1,\ldots,n$ of all the $K_i$ vanish. 
By strict lower triangularity, these are the only rows in which column $j$ could have a nonzero entry.
Hence $K_i e_j=0$ for all $i$, and \eqref{diag} gives $0=S_{jj}=\sum_i|K_i^*e_j|^2$. This proves the induction step.

If $R=0$, then $S=0$, so all $K_i$ vanish. Conversely, if all $K_i$ vanish, then \eqref{R} gives $R=0$. 
The mixed bracket formula preceding \eqref{R} identifies this condition with $[\g^{1,0},\g^{0,1}]=0$.
\end{proof}

For $k=2$, evaluating \eqref{Q} on $e_j$ gives $d=rS_{jj}+H(e_j)$. We first consider the case in which the two coefficients arising from \eqref{diag} have the same sign.

\begin{lemma}\label{ends}
If $\second\equiv c$ and $r(r+1)>0$, then $d=0$ and
$K_i=0$ for every $i$.
\end{lemma}
\begin{proof}
Put $D_{ij}=|K_i^*e_j|^2-|K_i e_j|^2$. Separating the term
$i=j$ in $S_{jj}$ gives
\begin{equation}\label{split}
 d=r\sum_{i\ne j}D_{ij}+(r+1)D_{jj}.
\end{equation}
Taking $j=1$ and $j=n$, respectively, we obtain
$$
\begin{aligned}
 d&=-r\sum_{i\ne1}|K_i e_1|^2-(r+1)|K_1e_1|^2,\\
 d&= r\sum_{i\ne n}|K_i^*e_n|^2+(r+1)|K_n^*e_n|^2 .
\end{aligned}
$$
If $r>0$, the first line gives $d\le0$ and the second gives $d\ge0$. If $r<-1$, both inequalities reverse. Thus $d=0$ in either case.

As in Proposition~\ref{ein}, suppose that all rows with index greater than $j$ vanish, a vacuous assumption for $j=n$.
Then $K_i e_j=0$ for all $i$, so \eqref{split} becomes
$$
 0=r\sum_{i\ne j}|K_i^*e_j|^2+(r+1)|K_j^*e_j|^2 .
$$
Since $r$ and $r+1$ have the same strict sign, each squared norm is zero. Descending induction completes the proof.
\end{proof}

\proofref{nil}
Since $Q=dg-r\Ric^{(2)}$ and $\tr S=0$, we have $\tr Q=nd$.
Substituting into \eqref{trace} and using $\Ric^{(1)}=0$ gives
$$
 (1+(n+2)r)\Ric^{(2)}+\Ric^{(3)}+\Ric^{(4)}
 =2(n+1)d\,g .
$$
Taking the trace and using Lemma~\ref{cross}, we obtain
$-2|w|^2=2n(n+1)d$. Thus
\begin{equation}\label{d}
 n(n+1)d=-|w|^2 .
\end{equation}
In particular, $d\le0$. If $d=0$, then $w=0$, so $\Ric^{(3)}=\Ric^{(4)}=0$ by Lemma~\ref{cross}. It follows that
$$
 (1+(n+2)r)S=0 .
$$
Whenever $r\ne-1/(n+2)$, Proposition~\ref{ein} now gives $K_i=0$ for every $i$. This proves the assertion under the assumption $c=0$.

It remains to prove $d=0$ in the stated ranges of $r$.
Since $K_n e_n=0$, Lemma~\ref{cross} gives $\Ric^{(3)}(e_n,\bar e_n)=-(K_n e_n)^*w=0$.
The same holds for $\Ric^{(4)}$, its adjoint. Evaluating the tensor identity above on $e_n$ and using \eqref{diag} yields
\begin{equation}\label{last}
 (1+(n+2)r)\sum_i|K_i^*e_n|^2=2(n+1)d .
\end{equation}
If $r>-1/(n+2)$, this gives $d\ge0$, hence $d=0$ by \eqref{d}.
If $r=-1$, \eqref{split} with $j=1$ gives $d=\sum_{i\ne1}|K_i e_1|^2\ge0$, with the same conclusion.
For $r<-1$ the result follows from Lemma~\ref{ends}.

Thus in every asserted case $R=0$ and $[\g^{1,0},\g^{0,1}]=0$. 
For real $U,V$, the imaginary part of $[U-\sqrt{-1}JU,V+\sqrt{-1}JV]=0$ gives $[JU,V]=[U,JV]$.
Since $\g^{1,0}$ is a subalgebra, expanding $[U-\sqrt{-1}JU,V-\sqrt{-1}JV]$ then gives $[JU,V]=J[U,V]$. Hence $J$ is bi-invariant.
\end{proof}

\begin{corollary}\label{nj}
Suppose the unitary coframe can be chosen so that $(K_i)_{ab}=0$ unless both $i<a$ and $b<a$. 
If $\second\equiv c$ with $\beta\ne0$, then $c=0$ and all $K_i$ vanish.
\end{corollary}
\begin{proof}
By Theorem~\ref{nil}, it suffices to consider $-1<r\le-1/(n+2)$. 
The extra condition gives $K_n=0$, so $H(e_n)=0$ and $d=rS_{nn}$. Substituting into \eqref{last} gives
$$
 (1+(n+2)r)S_{nn}=2(n+1)rS_{nn},
 \qquad (1-nr)S_{nn}=0 .
$$
Since $r<0$, we obtain $S_{nn}=d=0$.

For each $j$, the condition $i<a$ makes row $j$ of $K_j$ zero.
If all rows of index greater than $j$ have already vanished, then $K_i e_j=0$ for every $i$. Thus both terms in $H(e_j)$ vanish, and
$$
 0=d=rS_{jj}=r\sum_i|K_i^*e_j|^2 .
$$
Since $r\ne0$, row $j$ of every $K_i$ vanishes. Starting with $j=n$ and descending proves the claim.
\end{proof}

\begin{corollary}
  Let $(\g,J,g)$ be a nilpotent Hermitian Lie algebra with a nilpotent complex structure $J$.
  If $\mc_{\alpha,\beta}^{(2)}$ is constant for some $\alpha,\beta\in\mathbb R$ with $\beta\ne0$, then $g$ is Chern-flat and $(\g,J)$ is a complex Lie algebra.
  \end{corollary}

\begin{corollary}\label{othernil}
Let $(\g,J,g)$ be nilpotent and suppose $\mix\equiv c$ with $\beta\ne0$. 
For $k=1$ we have $c=0$ and $R=0$ for every $r$.
For $k=3,4$ the same conclusion holds if $c=0$ or $r\ge-2/(n+2)$.
Under the frame condition of Corollary~\ref{nj}, which holds for nilpotent complex structures, $c=0$ and $R=0$ for every $r$ and all four choices of $k$.
\end{corollary}
\begin{proof}
For $k=1$, Lemma~\ref{cross} gives $\Ric^{(1)}=0$, so $H\equiv d$.
This is the case $r=0$ of Theorem~\ref{nil}.

Now let $k=3$ or $4$ and put $b=|w|^2$. Taking the trace of \eqref{trace} gives $-2b=2(n+1)\tr Q$. 
On the other hand,$\tr Q=nd+rb$. Hence
$$
 \tr Q=-\frac{b}{n+1},\qquad
 nd=-\left(r+\frac1{n+1}\right)b .
$$
Both cross contractions vanish on $(e_n,\bar e_n)$, so $Q(e_n,\bar e_n)=d$. 
Evaluating \eqref{trace} in this direction gives
$$
 0\le S_{nn}=(n+2)d-\frac{b}{n+1}
 =-\frac{(n+2)r+2}{n}\,b .
$$
If $d=0$, the middle expression forces $b=0$. If $r>-2/(n+2)$, the last expression gives the same conclusion. 
At $r=-2/(n+2)$ we have $S_{nn}=0$, so \eqref{diag} gives $K_i^*e_n=0$ for all $i$.
Since $K_n e_n=0$ as well, we get $d=H(e_n)=0$, and hence $b=0$.

Thus $w=0$ whenever $c=0$ or $r\ge-2/(n+2)$. Lemma~\ref{cross} gives $\Ric^{(3)}=\Ric^{(4)}=0$, reducing the equation to $H\equiv d$ as in the first case.

For the last assertion, Corollary~\ref{nj} covers $k=2$, so it remains to consider $k=3,4$. 
The frame condition forces $K_n=0$, since a nonzero entry $(K_i)_{ab}$ requires $i<a\le n$.
By \eqref{diag} and Lemma~\ref{cross},
$$
 H(e_n)=0,\qquad \Ric^{(3)}_{n\bar n}=\Ric^{(4)}_{n\bar n}=0.
$$
Thus $c=\mix(e_n)=0$ for every $r$, and the case $c=0$ proved above gives $R=0$.
\end{proof}

\begin{remark}\label{rem:nilrange}
For $k=2$, a solution with $c\ne0$ must satisfy $-1<r<-1/(n+2)$ and $c/\beta<0$ by Theorem~\ref{nil}, \eqref{d} and \eqref{last}. At $r=-1/(n+2)$, \eqref{last} still gives $d=0$, but the coefficient of $S$ vanishes.
Corollary~\ref{nj} uses the additional condition $K_j^*e_j=0$ to handle this case.
\end{remark}

\section{Two-step solvable Lie algebras with a \texorpdfstring{$J$}{J}-invariant derived algebra}\label{sec2step}

Let $(\g,J,g)$ be a Hermitian Lie algebra of complex dimension $n\ge2$.
Suppose that $\g'=[\g,\g]$ is abelian and $J$-invariant.
Our aim is to show that the restriction of $Q$ to $(\g')^{1,0}$ vanishes under the flatness hypotheses of Theorem~\ref{two}.
The key point is that this restriction cannot be a nonzero multiple of the metric.

We first work with any $J$-invariant abelian ideal $\va$ containing $\g'$, where $0\ne\va\ne\g$. Write
$$
 \g^{1,0}=V\oplus W,\qquad V=\va^{1,0},\qquad W=V^\perp,
 \qquad m=\dim_\C V,\quad \ell=\dim_\C W.
$$
Choose unitary bases $e_1,\ldots,e_m$ of $V$ and $u_1,\ldots,u_\ell$ of $W$, in this order.
Since $K_yx=-[x,\bar y]^{1,0}$ and $\g'\subseteq\va$, every $K_y$ has image in $V$. 
Moreover, $K_v$ vanishes on $V$ for $v\in V$ because $\va$ is abelian. 
Thus, for $u,t\in W$ and $v\in V$, we may write
\begin{equation}\label{blocks}
 K_u v=A_u v,\qquad K_u t=B_u t,\qquad
 K_v u=C_u\bar v,\qquad K_v V=0.
\end{equation}
Here $A_u:V\to V$, $B_u:W\to V$ and $C_u:\bar V\to V$ are complex linear. 
Since $K_yx$ is linear in $x$ and antilinear in $y$, the maps $A_u$ and $B_u$ depend antilinearly on $u$, whereas $C_u$ depends linearly on $u$.

\begin{proposition}\label{twoBlocks}
In the above notation,
\begin{equation}\label{orth}
 \tr(C_u\ol{C_t})=0\qquad (u,t\in W).
\end{equation}
Moreover,
$$
 \Ric^{(1)}=0,\qquad \tr S=0,\qquad
 \Ric^{(3)}|_V=\Ric^{(4)}|_V=0,
$$
where restriction to $V$ means evaluation on $V\times\bar V$.
\end{proposition}
\begin{proof}
For $Z\in\va_\C$, the map $\ad_Z$ takes values in $\va_\C$ and vanishes on $\va_\C$. Its diagonal block on $\g^{1,0}$ therefore maps into $V$ and vanishes on $V$, so it has trace zero.
Since $[\g^{1,0},\g^{0,1}]\subseteq\va_\C$, Lemma~\ref{cross} applies.

Recall from its proof that $L_u\bar x=K_xu$ and $\tr(L_u\ol{L_t})=0$. 
By \eqref{blocks}, the first $m$ columns of $L_u$ are $C_u\bar e_j$, and all columns lie in $V$. Hence
$$
 L_u=\begin{pmatrix}C_u& *\\0&0\end{pmatrix},
 \qquad \tr(L_u\ol{L_t})=\tr(C_u\ol{C_t}),
$$
which proves \eqref{orth}.

Lemma~\ref{cross} gives $\Ric^{(1)}=0$. Since the first and second Ricci contractions have the same trace, $\tr S=0$.
For $v,z\in V$, the same lemma gives
$$
 \Ric^{(3)}(v,\bar z)=-z^*K_v^*w=-(K_vz)^*w=0.
$$
The assertion for $\Ric^{(4)}$ follows by taking the adjoint.
\end{proof}

Assume from now on that $\mix\equiv c$ with $\beta\ne0$.
Recall that $r=\alpha/\beta$, $d=c/\beta$ and $Q=dg-r\Ric^{(k)}$. We first compare the two sides of \eqref{Q} on $V$ as Hermitian forms in the quadratic monomials.

\begin{lemma}\label{rank2}
The form $Q|_V$ is positive semidefinite. If $p$ is its rank, then
\begin{equation}\label{bound}
 \frac{p(2m-p+1)}2\le
 \min\left\{\ell,\frac{m(m-1)}2\right\}.
\end{equation}
In particular, $Q|_V=0$ if it is a scalar multiple of $g|_V$ or if $\ell<m$.
\end{lemma}
\begin{proof}
For $v\in V$, we have $K_vv=0$ and $K_v^*v\in W$.
Thus \eqref{H} and \eqref{Q} give
\begin{equation}\label{sum}
 |v|^2Q(v,\bar v)=F(v)=|K_v^*v|^2
 =\sum_{a=1}^{\ell}|v^*C_{u_a}\bar v|^2.
\end{equation}
In particular, $Q|_V$ is positive semidefinite.

Choose the unitary basis of $V$ so that $Q|_V$ is diagonal, with eigenvalues $q_1,\ldots,q_m$, exactly $p$ of which are positive. 
Writing $v=\sum_i z_i e_i$, we obtain
$$
 |v|^2Q(v,\bar v)
 =\sum_i q_i|z_i^2|^2+\sum_{i<j}(q_i+q_j)|z_i z_j|^2.
$$
The coefficient matrix in the monomials $z_i z_j$ with $i\le j$ is diagonal. 
A coefficient vanishes precisely when both indices correspond to zero eigenvalues. Its rank is therefore
$$
 \frac{m(m+1)}2-\frac{(m-p)(m-p+1)}2
 =\frac{p(2m-p+1)}2.
$$

To compute the rank on the right of \eqref{sum}, write
$$
 D_u=\tfrac12(C_u+C_u^t),\qquad E_u=\tfrac12(C_u-C_u^t).
$$
Since $\bar v^t E_u\bar v=0$, each quadratic in \eqref{sum} depends only on $D_u$. 
More explicitly, let $M$ be the matrix whose $a$th row consists of the coefficients of $\ol{v^*C_{u_a}\bar v}=v^t\ol{D_{u_a}}v$ in the same monomials.
The coefficient matrix of the sum of squares is $M^*M$.
It has the same rank as $M$, namely $\dim_\C\operatorname{span}\{D_{u_1},\ldots,D_{u_\ell}\}$, since a symmetric matrix is determined by its quadratic form.
The two coefficient matrices agree by comparing the coefficients of $z_i z_j\bar z_s\bar z_t$ in \eqref{sum}.

This rank is at most $\ell$. For the second bound, observe that the trace of the product of a symmetric and a skew-symmetric matrix is zero. 
Thus \eqref{orth} with $t=u$ gives
\begin{equation}\label{twoNorm}
 0=\tr(C_u\ol{C_u})=\|D_u\|^2-\|E_u\|^2,
\end{equation}
where the norms are Hilbert--Schmidt norms. 
The linear maps $u\mapsto D_u$ and $u\mapsto E_u$ consequently have the same kernel and hence the same rank. 
The latter takes values in the space of skew-symmetric matrices, of dimension $m(m-1)/2$. This proves \eqref{bound}.

A nonzero scalar form would have $p=m$, contradicting $m(m+1)/2>m(m-1)/2$. 
If $p\ge1$, at least the $m$ monomials involving any fixed positive direction have positive coefficients.
Thus $\ell\ge m$, proving the last assertion.
\end{proof}

The next lemma explains why it suffices to determine $Q$ on $V$.
Once $K_v=0$ for all $v\in V$, the mixed terms in \eqref{Q} determine the remaining curvature matrices.

\begin{lemma}\label{finish}
If $Q|_V=0$, then $g$ is Chern-flat.
\end{lemma}
\begin{proof}
By \eqref{sum}, $\bar v^t D_{u_a}\bar v=0$ for all $v\in V$ and all $a$. Since $D_{u_a}$ is symmetric, it vanishes.
By linearity, $D_u=0$ for every $u\in W$, and \eqref{twoNorm} then gives $E_u=0$. Thus $C_u=0$, and \eqref{blocks} becomes
$$
 K_v=0,\qquad K_u=\begin{pmatrix}A_u&B_u\\0&0\end{pmatrix}
 \qquad(v\in V,\ u\in W).
$$
As $K_xx\in V$, we have $K_{K_xx}=0$ for every $x$.

Fix unit vectors $u\in W$ and $v\in V$. For $x=u+tv$ with $t\in\C$, we have $K_x=K_u$ and $K_u^*u=0$. 
Hence \eqref{H} reduces to
$$
 F(u+tv)=|t|^2\big(|A_u^*v|^2+|B_u^*v|^2\big)
         -|B_u u+tA_u v|^2.
$$
On the other hand, $|u+tv|^2=1+|t|^2$ and $Q(v,\bar v)=0$.
Thus the coefficient of $|t|^2$ on the right of \eqref{Q} is $Q(u,\bar u)=F(u)=-|B_u u|^2$. 
Comparing coefficients gives
$$
 v^*\big([A_u,A_u^*]+B_uB_u^*\big)v=-|B_u u|^2.
$$
Summing over a unitary basis of $V$ and using
$\tr[A_u,A_u^*]=0$, we find
$$
 \|B_u\|^2=-m|B_u u|^2.
$$
Both sides must vanish. Hence $B_u=0$, and the Hermitian matrix $[A_u,A_u^*]$ has zero quadratic form on every unit vector of $V$.
It follows that $[A_u,A_u^*]=0$. By homogeneity these identities hold for all $u\in W$.

Polarizing the last identity in $u$ gives $[A_u,A_t^*]=0$ for all $u,t\in W$. Indeed, substituting $u+t$ and $u+\sqrt{-1}t$ shows that the sum and the difference of $[A_u,A_t^*]$ and $[A_t,A_u^*]$ both vanish. 
Thus $[K_y,K_x^*]=0$ for all $x,y$. Since $K_yx,K_xy\in V$, equation \eqref{R} now gives
$$
 R_{x\bar y}=[K_y,K_x^*]-K_{K_yx}^*-K_{K_xy}=0.
$$
\end{proof}

\proofref{two}
If $\g'=0$, then all $K_x$ vanish, so $R=0$ and $c=0$.
Otherwise, take $\va=\g'$. 
This is a proper ideal, since $\g'=\g$ and the abelianness of $\g'$ would imply $\g'=0$.
In particular, $m,\ell>0$.

\emph{The cases $k=1,3,4$.}
By Proposition~\ref{twoBlocks}, $\Ric^{(k)}|_V=0$ in each case.
Thus $Q|_V=d\,g|_V$. Lemma~\ref{rank2} gives $Q|_V=0$, so $d=0$ and hence $c=0$. Lemma~\ref{finish} gives $R=0$.

\emph{The case $k=2$.}
Since $\tr S=0$, we have $\tr Q=nd$. Substituting $Q=dg-r\Ric^{(2)}$ into \eqref{trace} and using $\Ric^{(1)}=0$ gives
$$
 \big(1+(n+2)r\big)\Ric^{(2)}+\Ric^{(3)}+\Ric^{(4)}
 =2(n+1)d\,g.
$$
Restricting this identity to $V$ and applying Proposition~\ref{twoBlocks}, we obtain
\begin{equation}\label{restricted}
 \big(1+(n+2)r\big)\Ric^{(2)}|_V=2(n+1)d\,g|_V.
\end{equation}

If $(n+2)\alpha+\beta\ne0$, then $1+(n+2)r\ne0$.
It follows from \eqref{restricted} that $\Ric^{(2)}|_V$, and hence $Q|_V$, is a scalar multiple of $g|_V$.
Lemmas~\ref{rank2} and~\ref{finish} give $R=0$, which implies $c=0$ by the definition of mixed curvature.

If $r=-1/(n+2)$, the left-hand side of \eqref{restricted} vanishes. 
Since $V\ne0$, we obtain $d=0$ and hence $c=0$ without any further dimension assumption. 
If in addition $\dim_\R\g'>n$, then $2m>m+\ell$, that is, $m>\ell$.
Lemma~\ref{rank2} gives $Q|_V=0$, and Lemma~\ref{finish} again yields $R=0$.
\end{proof}

At the exceptional ratio, the second bound in \eqref{bound} also gives Chern flatness when the derived algebra has small complex dimension.

\begin{corollary}\label{5.4}
Under the hypotheses of Theorem~\ref{two}, suppose $k=2$ and put $m=\dim_\C(\g')^{1,0}$ and $\ell=n-m$.
Then $g$ is Chern-flat for every ratio $\alpha/\beta$ if $m\le2$ or if $\ad_X|_{\g'}$ commutes with $J|_{\g'}$ for every $X\in\g$.
In particular, if $g$ is not Chern-flat, then
$$
 r=-\frac1{n+2},\qquad c=0,\qquad w=0,\qquad 3\le m\le\ell.
$$
\end{corollary}
\begin{proof}
The case $m=0$ is immediate. If $1\le m\le2$, then $m(m-1)/2<m$, whereas the left-hand side of \eqref{bound} is at least $m$ whenever $p\ge1$. Thus $Q|_V=0$.

If the adjoint action on $\g'$ commutes with $J$, its complexification preserves $\bar V$. Hence $[u,\bar v]\in\bar V$ for $u\in W$ and $v\in V$, so
$$
 C_u\bar v=K_vu=-[u,\bar v]^{1,0}=0.
$$
Equation \eqref{sum} again gives $Q|_V=0$. In both cases Lemma~\ref{finish} proves Chern flatness.

Finally, taking the trace of the full tensor identity preceding \eqref{restricted} and using Lemma~\ref{cross} gives $-2|w|^2=2n(n+1)d$. 
Since $c=0$ by Theorem~\ref{two}, we have $w=0$. 
The remaining necessary conditions follow from
Theorem~\ref{two} and the first part of this corollary.
\end{proof}

\begin{corollary}
  Let $(\g,J,g)$ be a two-step solvable Hermitian Lie algebra of complex dimension $2\leq n\leq5$ with $J$-invariant derived algebra.
  If $\mc_{\alpha,\beta}^{(k)}$ is constant for some $k\in\{1,2,3,4\}$ and some $\alpha,\beta\in\mathbb R$ with $\beta\ne0$, then $g$ is Chern-flat.
  \end{corollary}
  
  \begin{proof}
  By Theorem~\ref{two}, it suffices to consider $k=2$.
  If $g$ were not Chern-flat, Corollary~\ref{5.4} would give $3\leq m\leq\ell$.
  Consequently,
  $$
  n=m+\ell\geq6,
  $$
  a contradiction.
  \end{proof}

\section{Bismut torsion-parallel manifolds}\label{secBTP}

Let $(M^n,g)$ be a Bismut torsion-parallel (BTP) manifold.
The Chern torsion $T$ satisfies $\nabla^bT=0$. 
Since $\nabla^b g=0$, the tensors $\eta$ and $B$ obtained from $T$ and $g$ are also $\nabla^b$-parallel. 
Thus $|\eta|$ and the rank of $B$ are constant on each connected component. We work on one such component.
In the balanced case we choose a frame adapted to $B$, whereas in the non-balanced case we use the direction determined by $\eta$.

When $\eta=0$, it follows from \eqref{balancedRic} that
$$
 \Ric^{(3)}=\Ric^{(4)}=\Ric^{(1)}.
$$
Thus for $k=3,4$ the constant mixed curvature equation is the same as for $k=1$. 
We revisit the calculation of Chen and Zheng~\citep[Theorem~3]{CZ}, paying particular attention to the case in which $B$ has rank two.

\proofref{btpbalanced}
For any nonzero $(1,0)$-vector $X$, multiplying \eqref{def} by
$|X|^4$ gives
\begin{equation}\label{btpquartic}
 \alpha\Ric^{(1)}(X,\bar X)|X|^2+\beta F(X)=c|X|^4,
 \qquad F(X)=R(X,\bar X,X,\bar X).
\end{equation}
Since $g$ is non-\ka, $T$ is nonzero and hence $B$ has positive rank. 
We consider the three cases in the classification of Zhao and Zheng~\citep[Theorem~1.1]{ZZ2025}.

\smallskip
\noindent\textit{Case 1. $\operatorname{rank}B=3$.}
In this case $g$ is Chern-flat. Both terms on the left of \eqref{btpquartic} vanish, so $c=0$.

\smallskip
\noindent\textit{Case 2. $\operatorname{rank}B=1$.}
Up to a constant rescaling, $g$ is the invariant metric on the Wallach threefold. 
Since rescaling multiplies both curvature terms in \eqref{def} by the same factor, we may use the normalization of \citep[(4.15)--(4.20)]{ZZ2025}. 
In the unitary frame used there,
$$
 \Ric^{(1)}=\operatorname{diag}(2,4,2),\qquad
 H(e_1)=H(e_2)=2,\qquad
 H\big((e_1+e_3)/\sqrt2\big)=\tfrac12.
$$
The directions $e_1$ and $e_2$ have the same holomorphic sectional curvature but different Ricci curvatures. Hence
$$
 2\alpha+2\beta=4\alpha+2\beta,
$$
so $\alpha=0$. Comparing $e_1$ with $(e_1+e_3)/\sqrt2$ now gives $2\beta=\beta/2$, so $\beta=0$. This contradicts $(\alpha,\beta)\ne(0,0)$.

\smallskip
\noindent\textit{Case 3. $\operatorname{rank}B=2$ (middle type).}
By \citep[Lemma~5.3 and (5.4)--(5.5)]{ZZ2025}, there is a local unitary frame in which the only nonzero components of $T$, up to skew-symmetry, are
$$
 T^1_{13}=a,\qquad T^2_{23}=-a,
$$
where $a>0$ is constant. In particular, $e_3$ spans $\ker B$.
Writing $\lambda_i=\Ric^{(1)}_{i\bar i}$ for $i=1,2$, we have
\begin{equation}\label{middledata}
\begin{aligned}
 B&=\operatorname{diag}(2a^2,2a^2,0),&
 \Ric^{(1)}&=\operatorname{diag}(\lambda_1,\lambda_2,0),\\
 R^b_{i\bar i i\bar i}&=\lambda_i-2a^2\quad(i=1,2),&
 R^b_{1\bar1 2\bar2}&=R^b_{2\bar2 1\bar1}=2a^2.
\end{aligned}
\end{equation}
All remaining components $R^b_{i\bar j p\bar q}$ vanish.
Here the diagonal entries of $R^b$ follow by taking the trace in the last two slots, since the first Bismut and Chern Ricci tensors agree for a balanced metric.

Write $X=x_1e_1+x_2e_2+x_3e_3$ and put $s=|x_1|^2$, $t=|x_2|^2$ and $u=|x_3|^2$.
By \eqref{middledata},
$$
 R^b(X,\bar X,X,\bar X)
 =(\lambda_1-2a^2)s^2+(\lambda_2-2a^2)t^2+4a^2st.
$$
To compute the torsion term in \eqref{diagBismut}, observe that
$$
 T(X,e_1)=-ax_3e_1,\quad T(X,e_2)=ax_3e_2,\quad
 T(X,e_3)=a(x_1e_1-x_2e_2).
$$
Consequently,
$$
 \sum_{j=1}^3 |g(T(X,e_j),\bar X)|^2
 =a^2\big(us+ut+(s-t)^2\big).
$$
Adding these two expressions gives
\begin{equation}\label{middleF}
\begin{aligned}
 F(X)&=(\lambda_1-a^2)s^2+(\lambda_2-a^2)t^2
        +2a^2st+a^2u(s+t)\\
     &=a^2(s+t)|X|^2+(\lambda_1-2a^2)s^2+(\lambda_2-2a^2)t^2.
\end{aligned}
\end{equation}

Since $F(e_3)=\Ric^{(1)}_{3\bar3}=0$, taking $X=e_3$ in
\eqref{btpquartic} gives $c=0$. Using the second expression in
\eqref{middleF}, we obtain
$$
\begin{aligned}
 0={}&\big((\alpha\lambda_1+\beta a^2)s
          +(\alpha\lambda_2+\beta a^2)t\big)(s+t+u)\\
     &+\beta\big((\lambda_1-2a^2)s^2+(\lambda_2-2a^2)t^2\big).
\end{aligned}
$$
For fixed $s,t>0$ we may vary $u$ freely in $[0,\infty)$.
Thus the coefficient of $u$ vanishes for all $s,t>0$, and the entire first line on the right vanishes. 
Comparing the coefficients of $s^2$ and $t^2$ in the second line gives two more conditions.
Together these are
\begin{equation}\label{middlecoeff}
 \alpha\lambda_i+\beta a^2=0,\qquad
 \beta(\lambda_i-2a^2)=0,\qquad i=1,2.
\end{equation}

If $\beta=0$, then $\alpha\ne0$, so $\lambda_1=\lambda_2=0$.
Conversely, $\Ric^{(1)}=0$ suffices in this case.
If $\beta\ne0$, the second equation in \eqref{middlecoeff} gives $\lambda_1=\lambda_2=2a^2$. 
Hence $\Ric^{(1)}=B$, and the first equation becomes $(2\alpha+\beta)a^2=0$. Since $a>0$, we obtain $2\alpha+\beta=0$. 
Conversely, if $\Ric^{(1)}=B$, then
\eqref{middleF} gives
$$
 \alpha\Ric^{(1)}(X,\bar X)|X|^2+\beta F(X)
 =(2\alpha+\beta)a^2(s+t)|X|^2.
$$
Thus the mixed curvature vanishes identically at this ratio.
\end{proof}

\begin{remark}\label{czcomponent}
  We clarify a point in the proof of Theorem~3 in \citep{CZ}.
  Using the notation of \citep[Eq.~(49)]{CZ}, we have
  $$
  \begin{aligned}
  R^b_{2\bar1 1\bar2}
  &=\Theta^b_{12}(e_2,\bar e_1)=x-2,\\
  R^b_{2\bar1 1\bar1}
  &=\Theta^b_{11}(e_2,\bar e_1)=\sqrt{-1}\,y.
  \end{aligned}
  $$
  In the final step of the proof, the value $\sqrt{-1}\,y$ was used for $R^b_{2\bar1 1\bar2}$.
  With the correct value $x-2$, the argument no longer rules out the case $2\alpha+\beta=0$ with $\beta\neq0$.
  As shown in Example~\ref{elliptic}, this case indeed occurs.
  \end{remark}

We use the elliptic bundle of \citep[Section~6]{SCT} with $m=1$.
We verify directly that its metric is BTP and satisfies
$\Ric^{(1)}=B$.

\begin{example}\label{elliptic}
Let $p_1,p_2$ denote the projections of $\C\mathbb P^1\times\C\mathbb P^1$ onto its two factors. Set
$$
 L=p_1^*\mathcal O(-1)\otimes p_2^*\mathcal O(1),\qquad
 M=L^\times/\langle v\mapsto 2v\rangle,
$$
where $L^\times$ is the complement of the zero section.
The projection $\pi$ from $M$ to the product has compact elliptic fiber $\C^*/2^{\mathbb Z}$. Since the base is compact, so is $M$.

Equip $L$ with the Hermitian norm induced by the two factors.
The function $\log\|v\|^2$ changes by the constant $\log 4$ under $v\mapsto 2v$, so $\zeta=\partial\log\|v\|^2$ descends to $M$.
Let $h_i$ be the Fubini--Study metric with local potential
$\log(1+|z_i|^2)$ on the $i$th factor. Define
$$
 h=\pi^*(p_1^*h_1+p_2^*h_2),\qquad
 g=h+\zeta\otimes\bar\zeta.
$$
In a local fiber coordinate $w$,
$$
 \|v\|^2=|w|^2\frac{1+|z_1|^2}{1+|z_2|^2},\qquad
 \zeta=\frac{dw}{w}+\sum_{i=1}^2
 \epsilon_i\frac{\bar z_i\,dz_i}{1+|z_i|^2},
 \qquad (\epsilon_1,\epsilon_2)=(1,-1).
$$
In particular, $\zeta$ is nonzero on the vertical line. The pullbacks $\varphi^1,\varphi^2$ of local unitary coframes on the two factors, together with $\varphi^3=\zeta$, form a unitary coframe for $g$. 
The pulled-back connection forms $\sigma_i$ satisfy
$$
 d\varphi^i=-\sigma_i\wedge\varphi^i,\qquad
 d\sigma_i=2\varphi^i\wedge\bar\varphi^i,\qquad
 d\zeta=-\sum_{j=1}^2\epsilon_j\varphi^j\wedge\bar\varphi^j.
$$

By \eqref{structure}, the Chern connection matrix is
$$
 \theta=\begin{pmatrix}
 \sigma_1&0&-\bar\varphi^1\\
 0&\sigma_2&\bar\varphi^2\\
 \varphi^1&-\varphi^2&0
 \end{pmatrix}.
$$
Indeed, this matrix is skew-Hermitian and substitution into the structure equations gives torsion forms of type $(2,0)$,
$$
 \tau^1=\varphi^1\wedge\zeta,\qquad
 \tau^2=-\varphi^2\wedge\zeta,\qquad \tau^3=0.
$$
Thus $T^1_{13}=1$ and $T^2_{23}=-1$ are the only nonzero components up to skew-symmetry. Their contributions to $\eta$ cancel, so $g$ is balanced and non-\ka.

By \eqref{gamma}, the Bismut connection matrix is
$$
 \theta^b=\operatorname{diag}
 (\sigma_1+\zeta-\bar\zeta,\ \sigma_2-\zeta+\bar\zeta,\ 0).
$$
Hence $\nabla^b e_3=0$ and $\nabla^b e_i=\theta^b_{ii}\otimes e_i$ for $i=1,2$. For any vector field $Y$ we obtain
$$
 (\nabla^b_YT)(e_i,e_3)
 =\epsilon_i\nabla^b_Ye_i-\theta^b_{ii}(Y)T(e_i,e_3)=0.
$$
Also $(\nabla^b_YT)(e_1,e_2)=0$ since $T(e_1,e_2)=0$ and both lines are preserved. This proves $\nabla^bT=0$.

Finally, $\tr\Theta=d\tr\theta=d\sigma_1+d\sigma_2$, so
$$
 \Ric^{(1)}=2h=\operatorname{diag}(2,2,0)=B
$$
in the dual frame. Thus $g$ is of middle type with $a=1$.
For every unit vector $X$, \eqref{middleF} yields
$$
 H(X)=h(X,\bar X)=1-|\zeta(X)|^2,\qquad
 \mc^{(3)}_{1,-2}(X)=\mc^{(4)}_{1,-2}(X)=0.
$$
Since $H(e_1)=1$, the metric is not Chern-flat.
\end{example}

We now allow arbitrary complex dimension $n\ge2$. When $\eta\ne0$, we show that both the holomorphic sectional curvature and the two Ricci contractions vanish in the direction dual to $\eta$.

\proofref{btpnonbalanced}
Since $\nabla^b\eta=0$, the length $\lambda=|\eta|$ is a positive constant. 
By Zhao and Zheng~\citep[Definition~1.6 and Proposition~1.7]{ZZ2026}, there is a local unitary frame satisfying
\begin{equation}\label{admissible}
 \eta=\lambda\varphi^n,\qquad T^n_{ij}=0,\qquad
 T^j_{in}=a_i\delta_{ij},\qquad a_n=0,\qquad
 \sum_{i=1}^n a_i=\lambda.
\end{equation}
As $\nabla^b$ preserves $g$ and $\eta$, it also preserves the unit vector $e_n$ dual to $\eta/\lambda$. Thus $R^b(e_i,\bar e_n)e_n=0$ for every $i$.

To compute $\Ric^{(4)}_{n\bar n}$, we need the Chern curvature components $R_{i\bar n n\bar i}$. 
Substituting $(i,n,n,i)$ into \eqref{compare} and using $\nabla^bT=0$ and $T^n_{ij}=0$, we get
$$
 -R_{i\bar n n\bar i}
 =-\sum_s T^s_{in}\ol{T^s_{ni}}-\sum_s|T^i_{ns}|^2.
$$
By skew-symmetry, the first sum with its minus sign is $\sum_s|T^s_{in}|^2=|a_i|^2$. 
For the second sum, $T^i_{ns}=-a_s\delta_{si}$, so $\sum_s|T^i_{ns}|^2=|a_i|^2$.
The two terms therefore cancel for each $i$, including $i=n$.
Taking $i=n$ and then summing over all $i$, respectively, gives
$$
 H(e_n)=R_{n\bar n n\bar n}=0,\qquad
 \Ric^{(4)}_{n\bar n}=\sum_i R_{i\bar n n\bar i}=0.
$$
Since the third and fourth contractions are adjoints, $\Ric^{(3)}_{n\bar n}=\ol{\Ric^{(4)}_{n\bar n}}=0$ as well.
Evaluating \eqref{def} at $e_n$ yields $c=0$ for $k=3,4$.
\end{proof}

\begin{remark}
The standard Hopf metric is a non-balanced BTP metric \citep[Proposition~1.8]{ZZ2026}. 
Its Chern curvature is $R_{i\bar j p\bar q}=P_{i\bar j}g_{p\bar q}$, where $P$ agrees with $g$ on the orthogonal complement of the radial line and vanishes on that line. 
Contracting gives $\Ric^{(3)}=\Ric^{(4)}=P$.
Since $H(X)=P(X,\bar X)$ for every unit vector $X$, we have
$$
 \mc^{(3)}_{\alpha,\beta}(X)=\mc^{(4)}_{\alpha,\beta}(X)
 =(\alpha+\beta)P(X,\bar X).
$$
Thus both mixed curvatures vanish when $\alpha+\beta=0$, although $H(X)=1$ for every horizontal unit vector $X$.
\end{remark}

\section{Examples and distinctions}\label{secExamples}
We use the Chern connection throughout and write $r=\alpha/\beta$ with $\beta\ne0$. 
The first two examples illustrate the two cases of Theorem~\ref{cod}. 
The first exhibits nonzero torsion on a compact Chern-flat quotient. 
The second realizes both exceptional ratios on a non-Chern-flat almost abelian Lie algebra. 
For flatness with respect to other Gauduchon connections on Lie groups, we refer to~\citep{VYZ}.

\begin{example}[A compact Chern-flat manifold with nonzero torsion]
\label{exCompactFlat}
The conclusion of Corollary~\ref{all} cannot be strengthened to the \ka{} condition, even on a compact quotient.

In complex dimension three, take
$$
 \lambda=0,\qquad v=0,\qquad A=\operatorname{diag}(1,-1)
$$
in \eqref{br}. Since $\lambda+2\re\tr A=0$, the Lie algebra is unimodular. 
The matrix $A$ is normal and $A+A^*\ne0$, so Corollary~\ref{cor:aa-flat} gives a Chern-flat, non-\ka{} metric.
Indeed, $K_1=\operatorname{diag}(0,1,-1)$ and $K_2=K_3=0$. 
The only possibly nonzero curvature matrix is $R_{1\bar1}=[K_1,K_1^*]=0$. Thus all four mixed curvatures vanish.

On invariant $(1,0)$-fields we have $\nabla_{e_i}=-K_i^*$.
Since $[e_1,e_2]=e_2$, it follows that
$$
 T(e_1,e_2)=\nabla_{e_1}e_2-\nabla_{e_2}e_1-[e_1,e_2]
 =-e_2-0-e_2=-2e_2 .
$$
This illustrates how nonzero torsion can occur on a Chern-flat Hermitian manifold~\citep{Boothby}.

To construct the compact quotient, put $B=\ad_E|_{\mathfrak b}$, where $E$ is the unit normal used in \eqref{br}. Then $B$ vanishes on $JE$ and acts by $\sqrt2$ and $-\sqrt2$ on the real two-planes corresponding to $e_2$ and $e_3$, respectively. Set
$$
 L=\begin{pmatrix}2&1\\1&1\end{pmatrix},\qquad
 \rho=\frac{3+\sqrt5}{2},\qquad t_0=\frac{\log\rho}{\sqrt2}.
$$
The eigenvalues of $L$ are $\rho$ and $\rho^{-1}$. Thus $\exp(t_0B)$ and $1\oplus L\oplus L$ are diagonalizable over $\R$ with the same eigenvalues and multiplicities. 
In a suitable real basis of $\mathfrak b$, the matrix of $\exp(t_0B)$ therefore lies in $\mathrm{SL}(5,\mathbb Z)$ and preserves the lattice $\Lambda$ spanned over $\mathbb Z$ by that basis. 
It follows that $\Gamma=t_0\mathbb Z\ltimes\Lambda$ is a cocompact lattice in $G=\R\ltimes_{\exp(tB)}\mathfrak b$. 
Indeed, $\Gamma\backslash G$ is a torus bundle over $\R/t_0\mathbb Z$ with fiber $\mathfrak b/\Lambda$.
The invariant Hermitian structure descends to this quotient.
\end{example}

\begin{example}[Vanishing mixed curvature without Chern flatness]
\label{exception}
Both exceptional ratios in Remark~\ref{rem:aa-unimodular} are sharp.
For $n\ge2$, take
$$
 \lambda\ne0,\qquad v=0,\qquad A=\lambda I_{n-1}
$$
in \eqref{br}. The Lie algebra is non-unimodular since $\lambda+2\re\tr A=(2n-1)\lambda\ne0$. Here $K_1=\lambda I_n$ and $K_i=0$ for $i>1$. Consequently,
$$
 R_{1\bar1}=S=-\lambda(K_1+K_1^*)=-2\lambda^2 I_n\ne0,
$$
and all other curvature matrices vanish.

For $x\ne0$, put $t=|x_1|^2/|x|^2$. Then
$H(x)=t\,x^*Sx/|x|^2=-2\lambda^2t$. The first contraction takes the trace of $R_{1\bar1}$, whereas the second retains the entire matrix $S$. 
In the third and fourth contractions only $R_{1\bar1 1\bar1}$ contributes. Thus
\begin{align*}
 \mc^{(1)}_{\alpha,\beta}(x)&=-2\lambda^2(n\alpha+\beta)t,\\
 \second(x)&=-2\lambda^2(\alpha+\beta t),\\
 \mc^{(3)}_{\alpha,\beta}(x)=\mc^{(4)}_{\alpha,\beta}(x)
 &=-2\lambda^2(\alpha+\beta)t .
\end{align*}
As $t$ ranges over $[0,1]$, the first mixed curvature is constant precisely when $r=-1/n$, and the third and fourth are constant precisely when $r=-1$. 
In each case the constant is zero although $R\ne0$. 
The second mixed curvature is never constant since $\beta\ne0$.

After choosing the sign of $E$ so that $\lambda>0$, this family realizes case~(ii) of Theorem~\ref{cod} with $D=0$.
\end{example}

We next consider two nilpotent Lie algebras. The first illustrates what the vanishing of all $K_i$ tells us about the Lie bracket.
The second explains why the first and second Ricci tensors lead to different mixed curvature equations.

\begin{example}[The Iwasawa manifold]\label{exIwasawa}
The almost abelian hypothesis in Corollary~\ref{cor:aa-nil} is essential. 
For a general nilpotent Lie algebra the conclusion $[\g^{1,0},\g^{0,1}]=0$ of Theorem~\ref{nil} still allows a nonzero bracket on $\g^{1,0}$.

On the complex Heisenberg group, choose an invariant unitary coframe satisfying
$$
 d\varphi^1=d\varphi^2=0,\qquad
 d\varphi^3=\varphi^1\wedge\varphi^2 .
$$
Since none of the structure equations has a $(1,1)$-term, $K_i e_j=-\sum_a d\varphi^a(\bar e_i,e_j)e_a=0$ for all $i,j$.
Thus the invariant frame is Chern-parallel and $R=0$.
However, $d\varphi^3(e_1,e_2)=1$, so
$$
 [e_1,e_2]=-e_3,\qquad T(e_1,e_2)=-[e_1,e_2]=e_3 .
$$
Hence all four mixed curvatures vanish on a nonabelian nilpotent Lie algebra. 
Taking the quotient by the subgroup of upper unitriangular matrices with Gaussian integer entries gives the compact Iwasawa manifold.
\end{example}

\begin{example}[The first Ricci tensor can vanish while the second does not]
\label{exRicci}
Consider the two-step nilpotent Lie algebra with unitary coframe
$$
 d\varphi^1=0,\qquad d\varphi^2=\varphi^1\wedge\bar\varphi^1 .
$$
Here $-d\varphi^2(\bar e_1,e_1)=1$, so $K_1e_1=e_2$ and all other $K_i e_j$ vanish. Thus
$$
 K_1=\begin{pmatrix}0&0\\1&0\end{pmatrix},\qquad K_2=0 .
$$
The only nonzero curvature matrix is
$$
 R_{1\bar1}=[K_1,K_1^*]
 =\begin{pmatrix}-1&0\\0&1\end{pmatrix}.
$$
By \eqref{single}, its zero trace gives $\Ric^{(1)}=0$, while $S=R_{1\bar1}+R_{2\bar2}=R_{1\bar1}\ne0$.

With $t=|x_1|^2/|x|^2$, we have $x^*Sx/|x|^2=1-2t$ and $H(x)=t(1-2t)$. Consequently,
$$
 \mc^{(1)}_{\alpha,\beta}(x)=\beta t(1-2t),\qquad
 \second(x)=(\alpha+\beta t)(1-2t).
$$
The difference $\second(x)-\mc^{(1)}_{\alpha,\beta}(x)$ is $\alpha(1-2t)$. 
Thus the vanishing of $\Ric^{(1)}$ does not eliminate the second Ricci term. Neither mixed curvature is constant, since both have quadratic coefficient $-2\beta\ne0$.
\end{example}

\begin{example}[An abelian ideal of codimension two without an abelian hyperplane]
\label{exAffine}
The class in Theorem~\ref{cod} strictly contains the almost abelian class in Corollary~\ref{aa}. 
To see this, let $\g$ be the underlying real Lie algebra of the complex affine group of the line. 
In a complex basis $e,y$ the bracket is $[e,y]=y$, and $J$ is multiplication by $\sqrt{-1}$.
Thus $\g'=\C y$ is a $J$-invariant abelian ideal of real codimension two.

Let $\mathfrak b$ be a real abelian subalgebra. If $\mathfrak b\subset\C y$, then $\dim_\R\mathfrak b\le2$.
Otherwise choose $X=ae+by\in\mathfrak b$ with $a\ne0$.
For every $Y=ce+dy\in\mathfrak b$ we have
$$
 0=[X,Y]=(ad-bc)y,
$$
so $Y=(c/a)X$. Again $\dim_\R\mathfrak b\le2$.
An abelian hyperplane would have real dimension three.

Finally, $\tr_\R(\ad_e)=2$, so $\g$ is non-unimodular.
Since the bracket is complex bilinear, all $K_i$ vanish in any invariant unitary frame. 
Hence every invariant Hermitian metric is Chern-flat. This example satisfies the hypotheses on the Lie algebra in both Theorems~\ref{cod} and~\ref{two}.
\end{example}

\textbf{Scope of the results.}
Assume $\mix\equiv c$ and $\beta\ne0$. Table~\ref{tab} lists sufficient conditions for $c=0$ and $R=0$. 
The entry \emph{all} means that no further condition on $r$ or $c$ is needed.
In the last two rows, $\va$ denotes a $J$-invariant abelian ideal of real codimension two.

\begin{table}[htbp]
\centering\small
\caption{Sufficient conditions for Chern flatness under constant mixed curvature}
\label{tab}
\setlength{\tabcolsep}{4pt}
\begin{tabular}{@{}llll@{}}
\toprule
Lie algebra & $k=1$ & $k=2$ & $k=3,4$\\
\midrule
Almost abelian & $r\ne-1/n$ & all & $r\ne-1$\\
Unimodular almost abelian & all & all & all\\
Nilpotent & all & (i) & (ii)\\
Nilpotent as in Corollary~\ref{nj} & all & all & all\\
$\g'$ abelian and $J$-invariant & all & (iii) & all\\
Unimodular with ideal $\va$ & all & all & all\\
With ideal $\va$ & $r\ne-1/n$ & all & $r\ne-1$\\
\bottomrule
\end{tabular}
\end{table}

\begin{itemize}
\item[(i)] Either $r$ satisfies \eqref{range}, or $c=0$ and
$r\ne-1/(n+2)$.
\item[(ii)] Either $c=0$ or $r\ge-2/(n+2)$.
\item[(iii)] Put $m=\dim_\C(\g')^{1,0}$ and $\ell=n-m$.
It suffices that at least one of the following conditions hold:
$$
 r\ne-\frac1{n+2},\qquad m\le2,\qquad m>\ell,\qquad
 [\ad_X|_{\g'},J|_{\g'}]=0\quad\text{for all }X\in\g .
$$
\end{itemize}

Example~\ref{exception} shows that the exclusions for $k=1,3,4$ in the first and last rows are necessary.

\Needspace{15\baselineskip}
\textbf{Open questions on the second mixed curvature.}
For $k=2$, the same exceptional ratio appears in conditions (i) and (iii) of Table~\ref{tab}. When $r=-1/(n+2)$ and $c=0$, equation~\eqref{Q} becomes
$$
 (n+2)F(x)=|x|^2x^*Sx .
$$
In both classes, taking the trace of \eqref{trace} and using Lemma~\ref{cross} gives $w=0$. However, the coefficient $1+(n+2)r$ of $S$ vanishes, so \eqref{trace} no longer determines $S$.

For nilpotent Lie algebras, this is the only case left open by Theorem~\ref{nil} when $c=0$. 
If $c\ne0$, Remark~\ref{rem:nilrange} shows that $-1<r<-1/(n+2)$ and $c/\beta<0$.
The frame condition in Corollary~\ref{nj} rules out both possibilities for a non-Chern-flat solution.

\begin{question}\label{q:nil}
Let $(\g,J,g)$ be a nilpotent Hermitian Lie algebra.
If $\second$ is constant with $\beta\ne0$, must $g$ be Chern-flat?
\end{question}

For a two-step solvable Lie algebra with $J$-invariant derived algebra, Theorem~\ref{two} gives $c=0$ for every $r$. 
Thus only$r=-1/(n+2)$ remains. By Corollary~\ref{5.4}, a non-Chern-flatsolution would require $3\le m\le\ell$, hence $n\ge6$.
By Lemmas~\ref{rank2} and~\ref{finish}, the rank $p=\operatorname{rank}(Q|_V)$, where $V=(\g')^{1,0}$, must satisfy
$$
 0<p,\qquad
 \frac{p(2m-p+1)}2\le
 \min\left\{\ell,\frac{m(m-1)}2\right\}.
$$
These bounds leave open whether positive rank is compatible with the full polarized identity~\eqref{polar} and the Jacobi identity. 
Since $\beta=-(n+2)\alpha$ and $\alpha\ne0$, we may normalize $\alpha=1$ in the vanishing equation.

\begin{question}\label{q:two}
Let $(\g,J,g)$ be a two-step solvable Hermitian Lie algebra with $J$-invariant derived algebra. If $\mc_{1,-(n+2)}^{(2)}\equiv0$, must $g$ be Chern-flat?
\end{question}

\end{document}